\documentclass[a4paper,11pt,reqno]{amsart}
\usepackage{epsfig,url,paralist}
\usepackage[dvipsnames]{xcolor}
\usepackage{amssymb}
\usepackage[normalem]{ulem}
\usepackage{fullpage,dynkin-diagrams}
\usepackage{amsmath}
\usepackage{fullpage}
\usepackage{hyperref,verbatim}
\usepackage[capitalize]{cleveref}
\usepackage{graphicx}
\usepackage{setspace}
\usepackage{enumitem,lineno}
\setlist{nolistsep}
\usepackage{lscape}
\usepackage{tikz}
\usetikzlibrary{backgrounds,scopes}
\usetikzlibrary{calc, intersections}
\usepackage[font=small]{caption}
\DeclareCaptionLabelFormat{tight}{#1~#2}
\usepackage{array, setspace, multirow, bigdelim, makecell, booktabs}

\newcommand{\cP}{\mathcal{P}}
\newcommand{\cL}{\mathcal{L}}

\makeatletter
\newcommand*\bigcdot{\mathpalette\bigcdot@{.7}}
\newcommand*\bigcdot@[2]{\mathbin{\vcenter{\hbox{\scalebox{#2}{$\m@th#1\bullet$}}}}}
\makeatother

\setlist[itemize]{itemsep=2pt, topsep=2pt} 
\setlist[enumerate]{itemsep=2pt, topsep=2pt}

\newenvironment{indentedparagraph}[1]%
  {\par\noindent\textit{#1}\par
   \begin{list}{}{\leftmargin=2em\rightmargin=0pt}\item[]}%
  {\end{list}\par}

\makeatletter
\newenvironment{proofsketch}{%
  \par\pushQED{\qed}%
  \normalfont
  \topsep6\p@\@plus6\p@\relax
  \trivlist
  \item[\hskip\labelsep \emph{Sketch of Proof.}\hspace{0.1em}]%
}{%
  \popQED\endtrivlist\@endpefalse
}
\makeatother

\newtheorem{theo}{Theorem}

\numberwithin{equation}{section}
\newtheorem{theorem}{Theorem}[section]

\newtheorem{theorem*}{Theorem}
\newtheorem{lem}[theorem]{Lemma}
\newtheorem{coro}[theorem]{Corollary}
\newtheorem{cor*}[theorem*]{Corollary}

\newtheorem{prop}[theorem]{Proposition}
\theoremstyle{definition}
\newtheorem{defn}[theorem]{Definition}
\newtheorem{num}[theorem]{}
\newtheorem{defns}[theorem]{Definitions}

\newtheorem{note}[theorem]{Note}
\newtheorem{construction}[theorem]{Construction}
\newtheorem{nota}[theorem]{Notation}
\newtheorem{fact}[theorem]{Fact}
\newtheorem{exm}[theorem]{Example}
\newtheorem{exms}[theorem]{Examples}

\numberwithin{theorem}{section}
\usepackage{fancyhdr}
\def\<{\langle}
\def\>{\rangle}
\newcommand{\Res}{\mathsf{Res}}

\newcommand{\PG}{\mathsf{PG}}

\newcommand{\N}{\mathbb{N}}
\newcommand{\pperp}{\perp\hspace{-0.15cm}\perp}
\newcommand{\Hthree}{\mathsf{H}_3}
\newcommand{\Hfour}{\mathsf{H}_4}
\newcommand{\Esix}{\mathsf{E}_6}
\newcommand{\Eseven}{\mathsf{E}_7}
\newcommand{\Eeight}{\mathsf{E}_8}
\newcommand{\Ffour}{\mathsf{F}_4}

\newcommand{\Dn}{\mathsf{D}_n}
\newcommand{\Cn}{\mathsf{C}_n}

\def\pointsize{0.8pt} 
\def\pointsizeq{0.6pt} 



\newcommand{\bnl}{\begin{tikzpicture}[scale=\drawingscaleCoxeterDiagrams]
\coordinate (0) at (-1, 0); 
\coordinate (1) at (0,0); 
\coordinate (1') at (0.2, 0);
\coordinate (2') at (0.8, 0);  
\coordinate (2) at (1, 0);  
\coordinate (3) at (2, 0); 
\draw[] (0) -- (1) -- (1');
\draw[dotted] (1') -- (2');
\draw[] (2') -- (2);
\draw[double] (2) -- (3);
\coordinate (caption) at (1.5,0); 
\node at (caption) [label={[label distance=-2mm]above:{\small \(  \)}}] {};
\node at (0) [circle, fill, inner sep=1pt, label={[label distance=-1mm]below:{\small \( p \)}}] {};
\node at (1) [circle, fill, inner sep=1pt, label={[label distance=-1mm]below:{\small \( l_1 \)}}] {};
\node at (2) [circle, fill, inner sep=1pt, label={[label distance=-1mm]below:{\small \( l_{n-2} \)}}] {};
\node at (3) [circle, fill, inner sep=1pt, label={[label distance=-1mm]below:{\small \( h \)}}] {};
\end{tikzpicture}}

\newcommand{\dnl}{\begin{tikzpicture}[scale=\drawingscaleCoxeterDiagrams]
\coordinate (0) at (-1, 0); 
\coordinate (1) at (0,0); 
\coordinate (1') at (0.2, 0);
\coordinate (2') at (0.8, 0);  
\coordinate (2) at (1, 0);  
\coordinate (3) at (2, 0.7); 
\coordinate (4) at (2, -0.7); 
\draw[] (0) -- (1) -- (1');
\draw[dotted] (1') -- (2');
\draw[] (2') -- (2) -- (3);
\draw[] (2) -- (4);
\coordinate (caption) at (1.5,0); 
\node at (caption) [label={[label distance=-2mm]above:{\small \(  \)}}] {};
\node at (0) [circle, fill, inner sep=1pt, label={[label distance=-1mm]below :{\small \( p \)}}] {};
\node at (1) [circle, fill, inner sep=1pt, label={[label distance=-1mm]below :{\small \( l_1 \)}}] {};
\node at (2) [circle, fill, inner sep=1pt, label={[label distance=1mm]right:{\small \( l_{n-2}\)}}] {};
\node at (3) [circle, fill, inner sep=1pt, label={[label distance=-1mm]above:{\small \(  \)}}] {};
\node at (4) [circle, fill, inner sep=1pt, label={[label distance=-1mm]below:{\small \( h \)}}] {};
\end{tikzpicture}}

\newcommand{\esechsl}{\begin{tikzpicture}[scale=\drawingscaleCoxeterDiagrams]
\begin{scope}[rotate=180]
\coordinate (1) at (0,0); 
\coordinate (2) at (1, 0);  
\coordinate (3) at (2, 0); 
\coordinate (4) at (3, 0); 
\coordinate (5) at (4, 0); 
\coordinate (6) at (2, -0.7); 
\draw[] (1) -- (2) -- (3) -- (4) -- (5);
\draw[] (3) -- (6);
\end{scope}
\node at (1) [circle, fill, inner sep=1pt, label={[label distance=-1mm]below:{\small \( h \)}}] {};
\node at (2) [circle, fill, inner sep=1pt, label={[label distance=-1mm]below:{\small \(  \)}}] {};
\node at (3) [circle, fill, inner sep=1pt, label={[label distance=-1mm]below:{\small \( l_2 \)}}] {};
\node at (4) [circle, fill, inner sep=1pt, label={[label distance=-1mm]below:{\small \( l_1 \)}}] {};
\node at (5) [circle, fill, inner sep=1pt, label={[label distance=-1mm]below:{\small \( p \)}}] {};
\node at (6) [circle, fill, inner sep=1pt, label={[label distance=-1mm]above:{\small \(  \)}}] {};
\end{tikzpicture}}

\newcommand{\esiebenl}{\begin{tikzpicture}[scale=\drawingscaleCoxeterDiagrams]
\begin{scope}[rotate=180]
\coordinate (0) at (-1,0); 
\coordinate (1) at (0,0); 
\coordinate (2) at (1, 0);  
\coordinate (3) at (2, 0); 
\coordinate (4) at (3, 0); 
\coordinate (5) at (4, 0); 
\coordinate (6) at (1, -0.7);
\end{scope} 
\draw[] (0) -- (1) -- (2) -- (3) -- (4) -- (5);
\draw[] (2) -- (6);
\node at (0) [circle, fill, inner sep=1pt, label={[label distance=-1mm]below:{\small \( h \)}}] {};
\node at (1) [circle, fill, inner sep=1pt, label={[label distance=-1mm]below:{\small \(  \)}}] {};
\node at (2) [circle, fill, inner sep=1pt, label={[label distance=-1mm]below:{\small \( l_3 \)}}] {};
\node at (3) [circle, fill, inner sep=1pt, label={[label distance=-1mm]below:{\small \( l_2 \)}}] {};
\node at (4) [circle, fill, inner sep=1pt, label={[label distance=-1mm]below:{\small \( l_1 \)}}] {};
\node at (5) [circle, fill, inner sep=1pt, label={[label distance=-1mm]below:{\small \( p \)}}] {};
\node at (6) [circle, fill, inner sep=1pt, label={[label distance=-1mm]below:{\small \(  \)}}] {};
\end{tikzpicture}}

\newcommand{\eachtl}{\begin{tikzpicture}[scale=\drawingscaleCoxeterDiagrams]
\begin{scope}[rotate=180]
\coordinate (-1) at (-2,0); 
\coordinate (0) at (-1,0); 
\coordinate (1) at (0,0); 
\coordinate (2) at (1, 0);  
\coordinate (3) at (2, 0); 
\coordinate (4) at (3, 0); 
\coordinate (5) at (4, 0); 
\coordinate (6) at (0, -0.7); 
\end{scope}
\draw[] (-1) -- (0) -- (1) -- (2) -- (3) -- (4) -- (5);
\draw[] (1) -- (6);
\node at (-1) [circle, fill, inner sep=1pt, label={[label distance=-1mm]below:{\small \( h \)}}] {};
\node at (0) [circle, fill, inner sep=1pt, label={[label distance=-1mm]below:{\small \(  \)}}] {};
\node at (1) [circle, fill, inner sep=1pt, label={[label distance=-1mm]below:{\small \( l_4 \)}}] {};
\node at (2) [circle, fill, inner sep=1pt, label={[label distance=-1mm]below:{\small \( l_3 \)}}] {};
\node at (3) [circle, fill, inner sep=1pt, label={[label distance=-1mm]below:{\small \( l_2 \)}}] {};
\node at (4) [circle, fill, inner sep=1pt, label={[label distance=-1mm]below:{\small \( l_1 \)}}] {};
\node at (5) [circle, fill, inner sep=1pt, label={[label distance=-1mm]below:{\small \( p \)}}] {};
\node at (6) [circle, fill, inner sep=1pt, label={[label distance=-1mm]below:{\small \(  \)}}] {};
\end{tikzpicture}}

\newcommand{\fvierl}{\begin{tikzpicture}[scale=\drawingscaleCoxeterDiagrams]
\coordinate (1) at (0,0); 
\coordinate (2) at (1, 0);  
\coordinate (3) at (2, 0); 
\coordinate (4) at (3, 0); 
\draw[] (1) -- (2);
\draw[double] (2) -- (3);
\draw[] (3) -- (4);
\node at (1) [circle, fill, inner sep=1pt, label={[label distance=-1mm]below:{\small \( p \)}}] {};
\node at (2) [circle, fill, inner sep=1pt, label={[label distance=-1mm]below:{\small \( l_1 \)}}] {};
\node at (3) [circle, fill, inner sep=1pt, label={[label distance=-1mm]below:{\small \( \pi \)}}] {};
\node at (4) [circle, fill, inner sep=1pt, label={[label distance=-1mm]below:{\small \( h \)}}] {};
\end{tikzpicture}}

\begin{document}
\title{On a note of Tits about geometries of type $\Hthree$}
\author[Sira Busch]{Sira Busch}

\author[Hendrik Van Maldeghem]{Hendrik Van Maldeghem}



\date{December 11, 2026}

\maketitle

\begin{abstract}
In \emph{A local approach to buildings}, Jacques Tits showed that a geometry of irreducible spherical type is a building precisely when it satisfies a certain intersection condition (Int) 
--- with the exception of the types $\Hthree$ and $\Hfour$, for which he wrote: 

\medskip \begin{indentedparagraph}{}
``I do not know whether $\Hthree$ and $\Hfour$ are true exceptions.'' \cite[p.\ 544]{Tits:81}.
\end{indentedparagraph} \medskip

The present paper settles this question for $\Hthree$, and the answer is that $\Hthree$ is indeed an exception: 
there exist geometries of type $\Hthree$ satisfying (Int) that are not buildings. 
This is possible precisely because no thick buildings of type $\Hthree$ exist, leaving room for exotic examples. 

To separate the buildings from the non-buildings, we introduce a further axiom (PP), motivated by the theory of parapolar spaces, and show that (Int) together with (PP) characterises buildings of type $\Hthree$. 
We thereby complete Tits' recognition theorem for this missing case, and, as a by-product, classify all non-thick geometries of type $\Hthree$ satisfying (Int). 
\end{abstract}

\medskip

\begin{center}
\begin{minipage}[c]{1\textwidth}
\begin{footnotesize}
\begin{tabular}{>{\arraybackslash} m{0.5\textwidth}  >{\arraybackslash} m{0.49\textwidth}}
\textbf{Author:} Sira Busch & \textbf{Author:} Hendrik Van Maldeghem\\
\textbf{E-mail:} sira@hi.is & \textbf{E-mail:} hendrik.vanmaldeghem@ugent.be\\
\textbf{Affiliation:} University of Iceland, Reykjavík, Iceland & \textbf{Affiliation:} Ghent University, Ghent, Belgium \\
\textbf{ORCID:} 0009-0009-0939-6543 & \textbf{ORCID:} 0000-0002-8022-0040
\end{tabular}
\end{footnotesize}
\end{minipage}
\end{center}

\section*{Introduction and statement of the main results}

The theory of \emph{buildings} was introduced to create a geometric framework for semi-simple algebraic
groups, among which Chevalley groups, and for classical groups and groups of mixed type (the latter
arising precisely in the theory of buildings). The geometric study of buildings is facilitated by defining
geometries having the same automorphism group, using a well-known procedure that resembles the
construction of Grassmannians of vector spaces. Studying these geometries amounts to studying the
corresponding (simple) groups, and researchers have used the geometry to prove nontrivial results about
the groups, see for example \cite{Asc:87}.

However, the correspondence between buildings and groups is not one-to-one, even if one restricts to
spherical buildings and to simple groups ``of algebraic origin''. Let us call a building and its related
geometries ``classical'' if they are related to a simple group of algebraic origin, that is, an algebraic,
classical, or mixed group. There then exist ``exotic'' buildings, and hence exotic geometries,
which behave very much like classical geometries, but have no interesting automorphism group (from
a group-theoretic point of view). Examples are exotic projective planes, freely constructed generalised
polygons and, away from the spherical case, exotic rank~$3$ affine buildings. In this realm, the
geometries of type $\Hthree$ play a rather isolated role, since there are no ``thick'' buildings of that type.
Several proofs of this fact can be found in the literature, e.g. \cite{Tits:77} and \cite{Mal:95}. The recent
proof in \cite{Bus:26} makes use of geometries that the author named ``icosahedral geometries''. They
are defined axiomatically, then proved not to exist, and finally proved to be equivalent to a building of
type $\Hthree$.

Sometimes it is necessary to recognise classical geometries without having the corresponding building
around. Such a recognition is studied in detail by Jacques Tits in his local approach \cite{Tits:81}. The
starting point is the Coxeter diagram and the way to attach such a diagram to an abstract geometry.
This led Tits to define ``geometries of type $M$'', where $M$ can be specified as a class of Coxeter
diagrams, or even a single diagram. One could hope geometries of type $M$ would correspond to
buildings of type $M$, but this is not true, since already at the time of Tits' paper there were known
counterexamples, such as the famous Neumaier geometry \cite{Neu:84}, which is a geometry of type
$\mathsf{C}_3$, but by no means a building.
However, Tits proved that one additional axiom, called (Int), across all (spherical)
types, suffices to characterise the buildings among the geometries of type $M$. He did not know, however,
whether this also holds for buildings of type $\Hthree$ or $\Hfour$. In the present
paper, we settle this for type $\Hthree$ (and in the non-thick case, also for $\Hfour$, leaving the thick case open, see \cref{sectionH4}). We show that, rather surprisingly, there exist
geometries of type $\Hthree$ that satisfy (Int) but are not buildings. In the non-thick case, we
show that each such geometry is nevertheless covered by a building. We also present an
example of a thick geometry of type $\Hthree$ satisfying (Int) which cannot be covered
by a building, since thick buildings of type $\Hthree$ do not exist. Hence our first main result can
be stated as follows.

\begin{theo}\label{mainresultA}
There exist both thick and non-thick geometries of type $\Hthree$ satisfying \emph{(Int)} that are not buildings.
\end{theo}

The natural question is which (simple) axiom is needed to ensure that a geometry of type $\Hthree$
satisfying (Int) \emph{is} a building. We present such an axiom, called (PP), inspired by the theory of
parapolar spaces (which likewise aims to characterise geometries arising from buildings by means of
geometric axioms). In that theory, two non-collinear points collinear to a common point are either
collinear to a unique point, or to a rank-$2$ building of type $\mathsf{C}_2$. Our axiom (PP) is the exact
analogue of this principle for $\Hthree$: it requires that two non-collinear points collinear to a common
point are collinear to a set of points contained in a line. This is precisely the condition that rules out
the exotic examples constructed in this paper. More precisely, (PP) reads as follows.

\begin{enumerate}
\item[\textbf{(PP)}] For any two points $p$ and $q$, if some point $z$ is collinear to both $p$ and $q$,
and $p,q,z$ are not in a common plane, then the set of points collinear to both $p$ and $q$
is contained in a line.
\end{enumerate}
Here, lines and planes are distinguished subsets of points whose properties are fixed by the
axioms. In our case, planes will always be projective planes or generalised projective planes, that is,
non-thick generalised triangles (see below).

Axiom (PP) highlights the special role of buildings of type $\Hthree$ among all spherical buildings: it
follows a different paradigm. Of course, in the thick case, this leads to the non-existence of geometries
of type $\Hthree$ satisfying (Int) and (PP), but in the non-thick case, such examples do exist, and we
provide an explicit construction of all of them. Hence our second main result reads as follows.

\begin{theo}\label{mainresultB}
A geometry of type $\Hthree$ satisfying \emph{(Int)} and \emph{(PP)} is a building of type $\Hthree$.
\end{theo}

Our proof proceeds through the class of \emph{icosahedral geometries}, which correspond to thick
buildings of type $\Hthree$. We show that a geometry of type $\Hthree$ satisfying (Int) and (PP) is an
icosahedral geometry, and then apply \cite{Bus:26}. To simplify this task, we introduce an alternative
axiom system for icosahedral geometries, suggested to the first author by an anonymous referee of
\cite{Bus:26}. On the one hand, these axioms are slightly easier to verify in our setting; on the other
hand, it may be useful in the future to recognise icosahedral geometries by means of a variety of
different axiom systems. We therefore introduce these particularly elegant axioms and prove that they
are equivalent to those introduced by the first author in \cite{Bus:26}. The latter axioms require slightly
less notation and vocabulary and are more intuitive: they do not require any additional thought
processes to be understood. Note that, even in the thick case, it is worthwhile to have different sets of
axioms, since it is conceivable that, in some geometric setting, one has to rule out a certain situation,
and that this is handled precisely by resorting to the thick icosahedral geometries.

Our construction of a thick geometry of type $\Hthree$ satisfying (Int) uses the method of ``free
construction'', in much the same way that generalised polygons of arbitrary diameter can be
constructed (see \cite{Hal:43} for the case of projective planes, that is, generalised $3$-gons, and
\cite{Tits:77} for the general case). The classification of the non-thick case is of independent interest:
it shows that every non-thick geometry of type $\Hthree$ satisfying (Int) is either a weak building or a
quotient of one, so the failure of (PP) alone is entirely accounted for by the existence of quotients.

\textbf{Structure of the paper.} Sections~\ref{PointLineGeometriesAndGeometriesOfTypeM} and \ref{IcosahedralGeometries} should be regarded as the preliminary sections.

In Section \ref{PointLineGeometriesAndGeometriesOfTypeM} we introduce
\emph{geometries of type $M$}
and use \emph{point-line geometries} (in particular \emph{projective spaces}) to provide examples.
We define \emph{generalised $m$-gons}, \emph{Coxeter diagrams}, and the properties \emph{(Res)}, \emph{(Int)}, \emph{(LL)}, \emph{(LH)}, \emph{(HH)}, and \emph{(O)}, following Tits' definitions exactly in \cite{Tits:81}.
We then state Proposition \ref{TitsProp} and Corollary \ref{TitsCoro}, which are Proposition 9 and
Corollary 6 in \cite{Tits:81}.
Thus, \cref{mainresultA} states that Corollary \ref{TitsCoro} does not hold for buildings of type $\Hthree$.

In Section \ref{IcosahedralGeometries}, we introduce icosahedral geometries axiomatically and prove
their equivalence with a second axiom system. We then prove the thick case of \cref{mainresultB}.

Theorem \ref{mainresultA} is proved in Sections~\ref{sectionThick} and ~\ref{sectionNonThick},
where, in Section~\ref{sectionThick}, we construct a thick geometry of type $\Hthree$ satisfying (Int) and,
in Section~\ref{sectionNonThick}, we handle the non-thick case of both Theorems~\ref{mainresultA} and~\ref{mainresultB}. We conclude the paper with some remarks about the case of type $\Hfour$ in Section ~\ref{sectionH4}.

\section{Point-line geometries and geometries of type $M$}\label{PointLineGeometriesAndGeometriesOfTypeM}
Geometries can be approached in several ways. We have chosen to introduce the \emph{point-line} 
approach, because it allows rather efficient terminology and notation, before defining rank~$n$ 
geometries  for $n\geq 2$, which we need for geometries of type $M$. 
  
\begin{defn}
A \textit{point-line geometry} is a pair $\Delta=(\cP,\cL)$, where $\cP$ is a set and $\cL$ is a set of 
subsets of $\cP$ of cardinality at least two. The elements of $\cP$ are called \textit{points}, and the 
elements of $\cL$ are called \textit{lines}. If $p \in \cP$ and $L \in \cL$ with $p\in L$, we say that the 
point $p$ \emph{lies on} the line $L$, and the line $L$ \emph{contains} the point $p$, or \emph{goes 
through} $p$. If two points $p$ and $q$ lie on a common line, they are called \textit{collinear}, denoted 
$p \perp q$. 
If $p \perp q$, and the line containing both $p$ and $q$ is unique, then we often denote that line by $pq$.
 
For any point $p$ and any subset $P \subseteq \cP$, we define 
\[p^\perp := \{q \in \cP\mid q \perp p\} \text{ and } P^\perp := \bigcap_{p \in P} p^\perp.\]
Note that, if there exists a line $L$ through a point $p$ in $\Delta$, then $p$ is on a common line with 
itself, and therefore $p \in p^{\perp}$. We sometimes call $p^\perp$ the \emph{perp of $p$}. We extend 
the collinearity relation to sets of points. For instance, we say that a point and a line are \emph{collinear} 
if that point is collinear to every point of the line.
\end{defn}

\begin{defn}
A \emph{projective plane} is a point-line geometry $(\mathcal{P}, \mathcal{L})$ such that 
\begin{enumerate}[label=(\roman*)]
\item for $p, q \in \mathcal{P}$, there always exists a unique $L \in \mathcal{L}$ such that $p,q \in L$. 
\item for $L, J \in \mathcal{L}$, $L \neq J$, there always exists a unique $p \in \mathcal{P}$ such that $p \in L \cap J$. 
\item there exist at least $4$ points of which any $3$ points are non-collinear. 
\end{enumerate}
\end{defn}

\begin{defn}
A point-line geometry $(\mathcal{P}, \mathcal{L})$ is called a \emph{projective space} if we are in one of the following scenarios:
\begin{enumerate}[ 
  leftmargin=4em,   
  rightmargin=1em,   
]
    \item $\mathcal{P}$ is the empty set.
    \item $\mathcal{P}$ consists of one point.
    \item $(\mathcal{P}, \mathcal{L})$ consists of one line with at least $3$ points.
    \item $(\mathcal{P}, \mathcal{L})$ is a projective plane.
    \item $(\mathcal{P}, \mathcal{L})$ has the following properties:
        \begin{enumerate}[label=(\roman*)] 
        \item For $p, q \in \mathcal{P}$, there always exists a unique $L \in \mathcal{L}$ such that $p,q \in L$.
        \item If $a,b,c,d$ are different points and $ab$ and $cd$ intersect, then $ad$ and $bc$ intersect.
        \item There exist at least $4$ points of which any $3$ points are non-collinear.
        \item Every line has at least three points.
        \item Any chain of subspaces has finite length. 
        \end{enumerate}
\end{enumerate}
\end{defn}

\begin{exm}
Let $V$ be a vector space of dimension $d+1$ at least $3$ over some skew field $\mathbb{L}$. 
Let $\cP$ be the set of $1$-dimensional subspaces of $V$, and let $\cL$ be the set of those subsets of $\cP$ that are contained in a given $2$-dimensional subspace of $V$.
Then the point-line geometry $(\cP,\cL)$ is a projective space, and denoted by $\PG(d, \mathbb{L})$\index{$\PG(d, \mathbb{L})$}, or $\PG(V)$\index{$\PG(V)$} (cf.\  \cite[Definition 5.2.1]{DiagramGeometry}).  
\end{exm}

It is well-known that, if $\Gamma$ is a projective space with more than one line, 
then $\Gamma$ is either a projective plane, 
or $\PG(d, \mathbb{L})$ for some integer $d > 3$ and some skew field $\mathbb{L}$ (cf.\ \cite[Ch.\,2, pp.\,36--37]{Handbook}).

\begin{defn}
Let $\Gamma = (\mathcal{P}, \mathcal{L})$ be a projective space. Then the \emph{dimension $\dim(\Gamma)$ of $\Gamma$}\index{projective space!dimension} is defined as follows.
\begin{equation*}
\dim(\Gamma) := 
\begin{cases}
  -1,  & \text{if $\mathcal{P}$ is the empty set.}\\
  0, & \text{if $\mathcal{P}$ consists of one point.}\\
  1, & \text{if $(\mathcal{P}, \mathcal{L})$ consists of one line with at least $3$ points.}\\
  2 ,& \text{if $(\mathcal{P}, \mathcal{L})$ is a projective plane.}\\
  d, & \text{if $(\mathcal{P}, \mathcal{L})$ is $\PG(d, \mathbb{L})$ for some integer $d > 3$,}\\
      & \text{and some skew field $\mathbb{L}$.}
\end{cases}
\end{equation*}
\end{defn}

\begin{defns}
Let $\Delta = (\cP,\cL)$ be a point-line geometry.  
\begin{enumerate}[label=(\roman*)]
\item A \emph{subspace} $\Delta'$ of $\Delta$ is a point-line geometry with a point set $\mathcal{P'} \subseteq \mathcal{P}$ 
and a line set $\mathcal{L'} \subseteq \mathcal{L}$ such that, 
if for two points $p,q \in \mathcal{P'}$ there exists a line $L \in \mathcal{L}$ carrying both, 
then $L$ is also contained in $\mathcal{L'}$ (and all points of $L$ are contained in $\mathcal{P'}$).
\item A \emph{proper subspace} is a subspace that does not coincide with $\Delta$ itself.
\item A subspace $S$ in which all points are collinear is called a \textit{singular subspace}. 
If, moreover, $S$ is not contained in any other singular subspace, it is called a 
\textit{maximal singular subspace}. 
\item A singular subspace is called \textit{projective} if, as a subgeometry, it is a projective space. 	
\item For a subset $P$ of $\cP$, the \textit{subspace generated by $P$} is denoted 
$\<P\>_\Delta = \<P\>$ and is defined to be the intersection of all subspaces containing $P$. 
A subspace generated by three mutually collinear points not on a common line is called a \textit{plane}. \newline
(Note that, in general, this is not necessarily a singular subspace.)			
\end{enumerate}
\end{defns}

Subspaces of point-line geometries are often regarded as point-line geometries themselves by 
considering the lines contained in them. This way, it makes sense, for instance, to talk about the dimension 
of a subspace of a projective space. 

Now we can define geometries over a type set $I$.

\begin{defns}[{\cite[\S\S 1.2]{Tits:81}}]
Let $I$ be a set. A \emph{geometry over I} is a system $\Delta=(X,\tau,*)$ 
consisting of a set $X$, 
a map $\tau \colon X \rightarrow I$, 
and a binary symmetric relation $*$ on $X$ 
such that for any two elements $x,y$ of $X$ whose images under $\tau$ are the same, 
the relation $x * y$ holds if, and only if, $x=y$.
We call $*$ the \emph{incidence relation}, 
$\tau$ the \emph{type map}, 
$I$ the \emph{type set}, 
and the cardinality of $I$ the \emph{rank} of $\Delta$. 
The image of an element or subset of $X$ under $\tau$ is called its \emph{type}.
\end{defns}

Clearly, a point-line geometry can be viewed as a geometry over $\{1,2\}$, or, more specifically and
intuitively, over $\{$point, line$\}$. We shall often freely change these points of view when it is
clear from the context which point of view we are dealing with. If not, then we explicitly mention it. Note
that going from a point-line geometry to a rank~2 geometry is unambiguous: we take the incidence
graph and the elements of the geometry are the vertices whereas the incidence relation is the
adjacency relation. Going from a rank~2 geometry to an incidence geometry is ambiguous: there
is a choice to make as to which type of vertices will be the points and which will be the lines. Moreover, if two
elements of the rank~2 geometry that we choose to be lines are incident to precisely the same
elements, then we cannot distinguish the lines they define. However, the latter will not occur in the sequel,
and, for the former, we will always mention which elements shall be called points and which lines.

\begin{exm}\label{projspacegeomoverI}
Let $\Delta$ be a projective space of dimension $n \geq 3$, and let $I$ be the set $\{1,2,\dots, n\}$.
Then we can view $\Delta$ as a geometry over $I$ in the following way.
The set $X$ is the set of all non-empty proper subspaces of $\Delta$.
A type map is given by $\tau \colon X \rightarrow I\colon U\mapsto \dim U+1$.
For two elements $x$ and $y$ of $X$, we define 
$x*y$ if $x$ is contained in $y$, or vice versa.
\end{exm}

\begin{defns}[{\cite[\S\S 1.2]{Tits:81}}]
Let $\Delta$ be a geometry over $I$, for some set $I$.
A \emph{flag} of $\Delta$ is a set of pairwise incident elements of $X$.
Two flags are said to be \emph{incident} if their union is a flag.

Let $F$ be a flag, and let $Y$ be the set of all elements of $X \setminus F$ incident to $F$.
Then the system 
\[ \Res_{\Delta} (F) := (Y, \tau_{|Y}, * \cap (Y \times Y)),\] 
considered as a geometry over $I \setminus \tau(F)$, is called the \emph{residue} of $F$ in $\Delta$.
\end{defns}

\begin{exm}\label{exmflag} 
Let $\Delta$ be a projective space of dimension $3$, viewed as a geometry $(X,\tau,*)$ over the set 
$I=\{1,2,3\}$ as before.
Let $p$ be a point, and let $L$ be a line in $\Delta$ such that $p \in L$. Then we can consider the flag 
$F:=\{p,L\}$ of type $\{1,2\}$.
The set $Y$ of all elements of $X \setminus F$ incident to $F$ is the set of all planes through $L$ in 
$\Delta$.
The type map $\tau$ assigns every element of $Y$ the type $3$, and two distinct elements of $Y$ are 
never incident.
In the case that $L$ is contained in exactly three planes, we can visualise the situation as in 
Figure~\ref{residuetikz}.

\begin{center}
\resizebox{3cm}{!}{\begin{tikzpicture}[scale=1.3]
\def\labeldist{0mm}
\def\s{1.5}

\foreach \i in {1,...,6} {
  \coordinate (P\i) at ({\s*cos(60*(\i-1))}, {\s*sin(60*(\i-1))});
}
\coordinate (C) at (0,0); 

\draw[thick, fill=black, opacity=0.1] (C) -- (P1) -- (P2) -- cycle;
\draw[thick] (C) -- (P1) -- (P2) -- cycle;

\draw[thick, fill=black, opacity=0.1] (C) -- (P2) -- (P3) -- cycle;
\draw[thick] (C) -- (P2) -- (P3) -- cycle;

\coordinate (A1) at (C);
\coordinate (A2) at (P2);
\coordinate (A3) at (P3);

\coordinate (B1) at (C);
\coordinate (B2) at (P1);
\coordinate (B3) at (P2);

\coordinate (C1) at (C);
\coordinate (C2) at (1.6,1);
\coordinate (C3) at (P2);

\draw[thick, fill=black, opacity=0.1] (C1) -- (C2) -- (C3) -- cycle;
\draw[thick] (C1) -- (C2) -- (C3) -- cycle;

\draw[thick, color=black, line width=1mm] (C1) -- (C3);

\node at (C) [circle, fill, inner sep=1pt, label={[label distance=\labeldist]above right:\(  \)}] {};   
\node at (P2) [circle, fill, inner sep=1pt, label={[label distance=\labeldist]above right:\(  \)}] {};   

\foreach \i in {1,2,3} {
    \node at (B\i) [circle, fill, inner sep=1pt, label={[label distance=\labeldist]above right:\(  \)}] {};   
    \node at (A\i) [circle, fill, inner sep=1pt, label={[label distance=\labeldist]above right:\(  \)}] {}; 	
    \node at (C\i) [circle, fill, inner sep=1pt, label={[label distance=\labeldist]above right:\(  \)}] {}; 	
} 
    \node at (C1) [circle, fill, inner sep=2pt, label={[label distance=\labeldist]left:\(  p \)}] {}; 
    \node at (C3) [label={[label distance=5mm]below left:\(  L \)}] {}; 
\end{tikzpicture}}

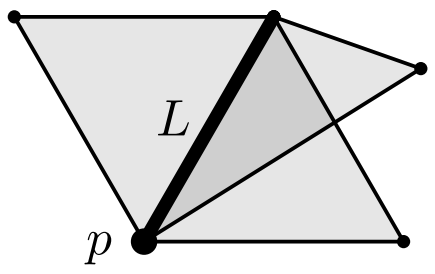
\captionof{figure}{The residue of the flag $\{p,L\}$.}\label{residuetikz}
\end{center}
\end{exm}

\begin{defn}[{\cite[\S\S 1.2]{Tits:81}}]
Given a geometry $\Delta=(X,\tau,*)$ over some set $I$, we can define the following graph.
The vertices are given by $X$, and edges join incident pairs.
This graph is called the \emph{incidence graph} of $\Delta$.

If $\Delta$ is a point-line geometry $(\cP,\cL)$, then the \emph{collinearity graph} is constructed by 
drawing a vertex for every point $p \in \mathcal{P}$ 
and drawing an edge between two points $p$ and $q$ if $p$ and $q$ are collinear. 
\end{defn}

\begin{defns}[{\cite[\S\S 1.2]{Tits:81}}]
Let $\Delta=(X,\tau,*)$ be a geometry over some finite set $I$.
\begin{itemize}
\item We say that $\Delta$ is \emph{connected} if its incidence graph is connected and nonempty.

\item We say that $\Delta$ is \emph{residually connected} if the residue of every flag of size at most $|I|-2$ (of size $|I|-1$) is connected (nonempty).

\item A \emph{panel} is a flag of size $|I|-1$. We say that a panel is \emph{thick (thin)} if it is contained in at least three (exactly two) other flags. We say that $\Delta$ is \emph{thick (thin)} if every panel is thick (thin). 
\end{itemize}
\end{defns}

\begin{note}
A residually connected geometry of rank $\geq 2$ is connected, since it is the residue of its empty flag {\cite[\S\S 1.2]{Tits:81}}.
\end{note}

\begin{defn}[{\cite[\S\S 1.4]{Tits:81}}]
Let $I$ be a finite set. For $m \in \N \cup \{ \infty \}$, $m \geq 2$, a geometry of rank $2$ is called a \emph{generalised $m$-gon} 
if its incidence graph has diameter $m$ and girth (minimum length of a cycle) $2m$, 
and if every vertex of the graph belongs to at least two edges.
\end{defn}
One can show that the last condition follows from the others, but this is not important for us. Generalised $2$-gons, $3$-gons and $5$-gons are also called generalised digons, triangles and pentagons, respectively. 

\begin{exm}\label{3=PP}
A projective plane, as a geometry of rank~$2$, is a generalised triangle, but, conversely, a generalised triangle is only a projective plane if, as a geometry of rank~$2$, it is thick. Viewing a generalised triangle $\Gamma$ as a point-line geometry in one of the two obvious ways, we will say that an element (point or line)  of $\Gamma$ is \emph{thick} (\emph{thin}) if it is incident with at least three (exactly two) other elements. 
\end{exm}

\begin{defns}[{\cite[\S\S 1.1]{Tits:81}}]
Let $I$ be a set.
A \emph{Coxeter diagram over $I$} is a function 
\[M \colon I \times I \rightarrow \N \cup \{\infty\}\] 
such that, for $i,j \in I$, $M(i,i)=1$ and $M(i,j)=M(j,i) \geq 2$ if $i\neq j$.
The elements of $I$ are called \emph{vertices of the diagram $M$}.
We can represent $M$ as a graph:
\begin{itemize}
\item the vertices correspond to the elements of $I$ and are indexed by $I$, 
\item two vertices $i$ and $j$ are joined by an edge of multiplicity $M(i,j)-2$;\newline
we do not draw an edge if $M(i,j)=2$.
\end{itemize}
We call $I$ the \emph{index set}, and the cardinality of $I$ the \emph{rank} of the Coxeter diagram.
We call $M$ \emph{irreducible} if $M$ is connected.
\end{defns}

\begin{nota}[{\cite[\S\S 1.1]{Tits:81}}]
Let $I$ be a set, $J$ a subset of $I$, and $M$ a Coxeter diagram over $I$.
The restriction of $M$ to $J \times J$, that is, the subdiagram of $M$
whose set of vertices is $J$, will be denoted by $M_J$.
\end{nota}

\begin{defn}[{\cite[\S\S 1.4]{Tits:81}}]\label{defnGeomOverM}
Let $M$ be a Coxeter diagram with index set $I$.
We define a \emph{geometry of type $M$} as a residually connected geometry over $I$ 
such that, for $i,j \in I$ and $i \neq j$, the residue of any flag of type $I \setminus \{i,j\}$ is a generalised $M(i,j)$-gon.
\end{defn}

\begin{fact}[{\cite[\S 1.4]{Tits:81}}]\label{(Res)}
Let $M$ be a Coxeter diagram with index set $I$. Every geometry of type $M$ has the following property.
\begin{enumerate}
\item[\textbf{(Res)}]
The residue of a flag of type $J \subset I$ in a geometry of type $M$ is a geometry of type $M_{I \setminus J}$.
\end{enumerate}
\end{fact}

\begin{defn}[{\cite[\S\S 6.2.2]{Tits:81}}]
Let $\Delta$ be a geometry over $I$. 
The \emph{shadow} of a flag $F$ on a subset $Y$ of $\Delta$ is the set of all elements of $Y$ which are incident to $F$.
\end{defn}


\begin{exm}
Let $\Delta$ be a point-line geometry consisting of $4$ points, $6$ lines, and $4$ planes, 
forming a tetrahedron as depicted in Figure \ref{shadowofflag}.
We consider the flag $F$ consisting of the point $p_0$ and the line $p_0p_1$. 
Let $Y$ be the set of the two planes $\<p_0, p_1, p_2\>$ and $\<p_0,p_2,p_3\>$ (i.e. the planes through the line $p_0p_2$).
Then the shadow of $F$ on $Y$ is $\<p_0, p_1, p_2\>$.

\begin{center}
\resizebox{3.6cm}{!}{\begin{tikzpicture}[scale=0.85, every node/.style={font=\small}]
\begin{scope}[rotate=180]
  \coordinate (A) at (0,  0); 
  \coordinate (B) at (1.7321,  1); 
  \coordinate (C) at (-1.7321,  1); 
  \coordinate (D) at (0, -2); 
  \coordinate (AC) at ($ (A) + 0.5*(C) - 0.5*(A) $);

  \fill[gray, opacity=0.7] (A) -- (B) -- (C) -- cycle;
  \fill[gray, opacity=0.3] (A) -- (C) -- (D) -- cycle;
  \draw[line width=4pt, color=black] (A) -- (B);

  \node at (A) [circle, fill, inner sep=3pt, color=black] {};

  \draw[thick] (A) -- (B) -- (C) -- cycle; 
  \draw[thick] (C) -- (D);  
  \draw[thick] (A) -- (D) -- (B); 

  \foreach \v/\name in {A/A, B/B, C/C, D/D}
    \fill (\v) circle (1pt) node[anchor=south east, yshift=1pt] {};

  \node at (A) [label={[label distance=-1mm,  yshift=1mm]right:{\small \( p_0 \)}}] {};
  \node at (B) [label={[label distance=-1mm, yshift=1mm]left:{\small \( p_1 \)}}] {};
  \node at (C) [label={[label distance=-1mm, yshift=1mm]right:{\small \( p_2 \)}}] {};
  \node at (D) [label={[label distance=-1mm]above:{\small \( p_3\)}}] {};
\end{scope}
\end{tikzpicture}}\captionsetup{width=0.89\linewidth}
\captionof{figure}{The shadow of the flag $\{p_0, p_0p_1\}$ on the set $\{\<p_0, p_1, p_2\>, \<p_0,p_2,p_3\>\}$ is $\<p_0, p_1, p_2\>$.}\label{shadowofflag}
\end{center}
\end{exm}

\begin{note}
In the following, we mention \emph{buildings}, however we will not define buildings as we will only need them in the non-thick case in \cref{sectionNonThick}. For a precise definition, we refer to \cite[\S 1.5]{Tits:81}. For us, it will be enough to know that in a building of type $\Hthree$, viewed as a geometry of type $\Hthree$, every pair of flags is contained in an \emph{icosahedron}, meaning, the rank~$3$ geometry induced on the vertices, edges and faces of an icosahedron (these are the so-called \emph{apartments}). For the rest it will not be important for this article to know about buildings, 
since we have the result of \cite{Bus:26} 
that tells us that thick icosahedral geometries correspond to thick buildings of type $\Hthree$,
we only need to know about geometries of type $M$ and icosahedral geometries (which we define in Definition \ref{icosgeom}) 
to prove our main result in the thick case.
We mention buildings in the following to state Tits' previous results.
\end{note}

\begin{fact}[{\cite[\S\S 6.2.2]{Tits:81}}]
If $\Delta$ is a building of spherical type $M$, then $\Delta$ --- viewed as a geometry over $M$ (as in \cite[\S 1.6]{Tits:81}) --- 
has the following property.
\begin{enumerate}
\item[\textbf{(Int)}] The intersection of the shadows of two elements $x$ and $y$ of $\Delta$ on the set $\Delta_i$
is either empty, or the shadow on $\Delta_i$ of a flag incident to $x$ and $y$.
\end{enumerate}
\end{fact}

\begin{fact}[{\cite[\S\S 6.2.3]{Tits:81}}]\label{Intimpliesothers}
Let $M$ be one of the diagrams of Figure \ref{DiagramsForTitsResults}, and let $\Delta$ be a geometry of type $M$.

\def\drawingscaleCoxeterDiagrams{0.8}
\begin{center} 
{\renewcommand{\arraystretch}{0.1}\begin{tabular}{ >{\centering\arraybackslash} m{1cm} >{\centering\arraybackslash} m{3.5cm} >{\centering\arraybackslash} m{2cm} >{\centering\arraybackslash} m{1cm} >{\centering\arraybackslash} m{5.5cm}}\toprule
$\Ffour$ & \fvierl & & $\Esix$ & \esechsl\\ 
\addlinespace
$\Cn$  & \bnl & & $\Eseven$ & \esiebenl \\
\addlinespace
$\Dn$ & \dnl & & $\Eeight$ & \eachtl \\ \bottomrule
\end{tabular}}
\captionof{table}{The diagrams to be considered in Fact \ref{Intimpliesothers} and Proposition \ref{TitsProp}.}
\label{DiagramsForTitsResults}
\end{center}

The elements of type $p$, $l_1$, and $h$ will be called \emph{points}, \emph{lines} and \emph{hyperlines} respectively.
Property (Int) implies the following other properties.
\begin{enumerate}
\item[\textbf{(LL)}] If two lines are both incident to two distinct points, they coincide.
\item[\textbf{(LH)}] If a line and a hyperline are both incident to two distinct points, they are incident.
\item[\textbf{(HH)}] If two distinct hyperlines are both incident to two distinct points, the latter are incident to a line.
\item[\textbf{(O)}] If two elements of type $l_i$ (for some $i$) have the same shadow in the set of all points, they coincide.
\end{enumerate}
\end{fact}

In \emph{A local approach to buildings}, Jacques Tits showed the following two results.

\begin{prop}[{\cite[Proposition 9]{Tits:81}}]\label{TitsProp}
The geometry $\Delta$ is a building if, and only if, it has the following properties:
\begin{itemize}
\item if $M=\Cn$, $\Dn$, or $\Esix$, properties \emph{(O)} and \emph{(LL)},
\item if $M=\Eseven$, properties \emph{(O), (LL)}, and \emph{(LH)},
\item if $M=\Eeight$ or $\Ffour$, properties \emph{(O), (LL), (LH)}, and \emph{(HH)}.
\end{itemize}
\end{prop}

\begin{coro}[{\cite[Corollary 6]{Tits:81}}]\label{TitsCoro}
A geometry of irreducible spherical type different from $\Hthree$ and $\Hfour$ is a building if, and only if, it satisfies condition \emph{(Int)}.
\end{coro}

\begin{lem}\label{noteH3}
For geometries of type $\mathsf{H}_3$, Axiom (Int) is equivalent with \emph{(LL)} and \emph{(O)} taken together, with respect to the labelling 
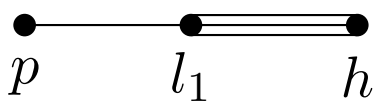
\begin{tikzpicture}[scale=1.1,baseline=-0.5ex]
\node [inner sep=0.8pt,outer sep=0.8pt] at (-2,0) (2) {$\bullet$};
\node [inner sep=0.8pt,outer sep=0.8pt] at (-1,0) (4) {$\bullet$};
\node [inner sep=0.8pt,outer sep=0.8pt] at (0,0) (5) {$\bullet$};
\draw (-2,0.01)--(0,0.01);
\draw (-1,0.07)--(0,0.07);
\draw (-1,-0.05)--(0,-0.05);
\node at (-2,-0.3) {$p$};
\node at (-1,-0.3) {$l_1$};
\node at (0,-0.3) {$h$};
\end{tikzpicture}. 
\end{lem}

\begin{proof}
Obviously, (LL) and (O) follow from (Int). Now, suppose~(LL) and (O) are satisfied. The readers 
can easily verify by themselves that the intersection of the point shadows of two elements $x$ and $y$ is 
a point shadow of an element incident with both $x$ and $y$ precisely because the intersection of the 
shadows of two lines is either empty, a point, or the shadow of a line (and then the two lines coincide). 
Suppose now $x$ and $y$ have shadows $S(x)$ and $S(y)$ on the set of lines.  If $x$ and $y$ are both 
points, then (Int) follows again from~(LL). If they have different types, then the intersection of their 
shadows is the shadow of the flag $\{x,y\}$. Suppose now that they are both (distinct) hyperlines (which 
are generalised $3$-gons here). If $|S(x)\cap S(y)|\leq 1$, then (LL) is satisfied. If 
$|S(x)\cap S(y)|\geq 2$, then all lines in the residue of $x$ intersecting two distinct members of $S(x)$ 
belong, by (LL), also to $S(y)$. Repeating this argument, we conclude that $S(x)=S(y)$. Then, by the 
digon property, the point shadows of $x$ and $y$   also coincide and (Int) follows from (O). Finally, let 
$H(x)$ and $H(y)$ be the hyperline shadows of two elements $x,y$. Suppose $|H(x)\cap H(y)|\geq 2$. If 
$x$ and $y$ are both points, they must be collinear and (LL) implies that $H(x)\cap H(y)$ is the shadow 
of a unique line. If $x$ and $y$ are both lines, then by the previous argument (with line shadows), 
$x=y$. Suppose now $x$ is a point and $y$ is a line. If they are incident, then by the digon property, 
$H(y)\subseteq H(x)$ and (Int) follows. If they are not incident, then the argument in the case of line 
shadows again implies that there is at most one plane incident with both $x$ and $y$, and (Int) is 
proved. 
\end{proof}

\section{Icosahedral Geometries}\label{IcosahedralGeometries}

It is explained in \cite[\S 6]{Bus:26} that thick buildings of type $\Hthree$ correspond to certain point-line geometries called \emph{thick icosahedral geometries}.
We want to use this description to show something analogous to \cref{TitsCoro}, but slightly weaker, for geometries of type $\Hthree$. 
Therefore, we present the definition of \emph{icosahedral geometries} in this subsection.
Before that, we define the distance between two points and the diameter of a point-line geometry, 
and introduce some notation.

\begin{defns}
Let $\Delta = (\cP,\cL)$ be a point-line geometry.  
\begin{enumerate}[label=(\roman*)]
\item The \emph{distance between two points} $p$ and $q$ in $\Delta$ is the graph distance between the corresponding vertices in the collinearity graph.
\item We define the \emph{diameter of $\Delta$} to be the maximal distance that two points in $\Delta$ can have, and $\infty$ if such a maximum does not exist.
\end{enumerate}
\end{defns}

\begin{nota}
The geometries we are interested in have diameter $3$. 
For point-line geometries of diameter $3$, we introduce the following notation.
\begin{enumerate}[label=(\roman*)]
\item If two points $p$ and $b$ have distance $2$, then we write $p \pperp b$. 
\item We denote by $p^{\pperp}$ the set of all points of $\Delta$ that are at distance $2$ from $p$.
\item We call two points $p$ and $b$ \emph{opposite} if they have distance $3$. 
\end{enumerate}
\end{nota}

We can now define \emph{icosahedral geometries}.

\begin{defn}[{\cite[Definition 2.8]{Bus:26}}]\label{icosgeom}
An \emph{icosahedral geometry} $\Delta$ is a point-line geometry such that the following axioms are satisfied.
\begin{enumerate}
\item[(I1)] $\Delta$ has diameter $3$, and two distinct points $p$ and $q$ can have one of the following relations.
    \begin{enumerate}[label=(\roman*)]
    \item $p$ and $q$ are collinear, and there is a unique line containing $p$ and $q$, which is denoted by $pq$,
    \item $p$ and $q$ have distance $2$, and $p^{\perp} \cap q^{\perp}$ is a line,
    \item $p$ and $q$ are opposite, and $p^{\perp} \cap q^{\pperp}$ and $p^{\pperp} \cap q^{\perp}$ are generalised pentagons.
    \end{enumerate}
\item[(I2)] For every point $p$, there exists a point $q$ which is opposite $p$.
\item[(I3)] For a point $p$ and a line $L$ not containing $p$, we have that
    \begin{enumerate}[label=(\roman*)]
    \item if $p$ is collinear with $2$ points of $L$, then $p$ is collinear with all points of $L$,
    \item if $p$ has distance $2$ to two points of $L$, then $p$ has distance at most $2$ to all points of $L$,
    \item if $p$ has distance $2$ to all points of $L$, then there exists a unique point $q$ such that $p \perp q \perp L$,
    \item if $p$ is opposite some point of $L$, then there exists exactly one point on $L$ at distance $2$ from $p$.
    \end{enumerate}
\end{enumerate}
\end{defn}

A referee proposed an alternative definition for icosahedral geometries, 
and we want to include it here and show its equivalence to the original definition 
(Proposition \ref{equivdefn}).
For that, we first need some more vocabulary.

\begin{defns}
Let $\Delta = (\cP,\cL)$ be a point-line geometry.  
\begin{enumerate}[label=(\roman*)]
\item A \emph{geometric hyperplane} $H$ of $\Delta$ is a subspace of $\Delta$ such that every line of $\Delta$ contains at least one point of $H$. 
We also say: each line of $\Delta$ \emph{intersects} or \emph{meets} $H$. 
Usually we omit the ``geometric'' and just say \emph{hyperplane}. 
If $H$ is a proper subspace of $\Delta$, then we call $H$ a \emph{proper hyperplane}.
\item $\Delta$ is called a \emph{partial linear space} if, and only if, any two distinct points are collinear with at most one line.
\end{enumerate}
\end{defns}

\begin{prop}\label{equivdefn}
Let $\Delta$ be a point-line geometry, let $p$ be a point in $\Delta$, and let $X_i (p)$ be the set of points at distance at most $i$ from $p$.
Then $\Delta$ is an icosahedral geometry if, and only if, the following axioms hold.
\begin{enumerate}
\item[(Ic1)] $\Delta$ is a connected partial linear space.
\item[(Ic2)] For all points $p$ in $\Delta$, $X_1(p)$ is a subspace and $X_2 (p)$ is a proper hyperplane of $\Delta$.
\item[(Ic3)] For any two points $p$ and $q$ at distance $2$ the following hold.
    \begin{enumerate}
    \item[(a)] The subspace $X_1(p) \cap X_1(q)$ is a line.
    \item[(b)] Moreover, if $q'$ is a point in $X_1(q) \cap X_2(p)$ such that $qq' \cap X_1(p) = \varnothing$, then
    \[|X_1(p) \cap X_1(q) \cap X_1(q')|=1.\]
    \end{enumerate}
\end{enumerate}
\end{prop}

\begin{proof} 
First, we note that (Ic1) is equivalent to (I1)(i), and (Ic3)(a) is equivalent to (I1)(ii).

\textbf{Claim 1.} (Ic2) implies that $\Delta$ has diameter exactly $3$.

If the diameter of $\Delta$ were less than $3$, then $X_2 (p)$ could not be a proper hyperplane.
Suppose there exist two points $p$ and $q$ at distance at least $4$.
Then every point collinear to $q$ would be at distance at least $3$ from $p$.
But every line has to intersect $X_2(p)$.

\textbf{Claim 2.} (Ic3)(b) and (Ic2) imply that  for any two opposite points $p$ and $q$, 
the subspace $X_1(p) \cap X_2(q)$ is a generalised pentagon.

\emph{Step 1.} We first prove that there are no triangles or quadrangles in $X_1(p) \cap X_2(q)$.
Suppose there were a triangle with points $a_1$, $a_2$ and $a_3$ in $X_1(p) \cap X_2(q)$.
The point $q$ has distance $2$ to all points of the line $a_1a_2$.
According to (Ic3)(b) there exists a unique point $x$ in $|X_1(q) \cap X_1(a_1) \cap X_1(a_2)|$.
Again, according to (Ic3)(b) there exists a unique point $y$ in $|X_1(x) \cap X_1(p) \cap X_1(a_3)|$.
Since $q$ has distance $3$ to $p$, $y$ has to be the unique point on $pa_3$ at distance $2$ to $q$.
Hence, $y=a_3$.
With that, $x$ is collinear to $a_1$, $a_2$ and $a_3$, contradicting the fact that 
$x^\perp \cap p^\perp$ can only be a line.

By (Ic3)(a) there are no quadrangles in  $X_1(p) \cap X_2(q)$ either.

\emph{Step 2.} We now prove that for any two non-collinear points $u$ and $v$ in  
$X_1(p) \cap X_2(q)$ there exists a point $m$ in $X_1(p) \cap X_2(q)$ collinear to both $u$ and $v$.

Let $M$ be the line $u^\perp \cap v^\perp$. 
Then $M$ goes through $p$.
According to (Ic2) there is a unique point $m$ on $M$ at distance $2$ to $q$.

\emph{Step 3.} Next we prove that for any two non-intersecting lines $L_1$ and $L_2$ in  
$X_1(p) \cap X_2(q)$ there exists a line $J$ in $X_1(p) \cap X_2(q)$ that intersects both 
$L_1$ and $L_2$.

The line $L_1$ is collinear to a unique point $x_1$ collinear to $q$.
By (Ic2) there exists at least one point $y_2 \in L_2$ at distance $2$ from $x_1$.
Note that $x_1$ is not collinear to any point of the line $py_2$, because $x_1$ cannot be collinear to $y_2$, since $L_1$ and $L_2$ are disjoint, and if it were collinear to a different point of $py_2$ then $q$ would be at distance $2$ from $p$ by (Ic2).
By (Ic3)(b) $|X_1(x_1) \cap X_1(y_2) \cap X_1(p)| = 1$, and we call the point in this intersection $y_1$.
Now $J:=y_1y_2$ is a line in $X_1(p) \cap X_2(q)$ that intersects both $L_1$ and $L_2$.

This completes the proof of Claim 2. 

Note that the conclusion of Claim 2 is equivalent to (I1)(iii).

\textbf{Claim 3.} (I1)-(I3) imply (Ic1)-(Ic3).

Suppose (I1)-(I3) hold. Then (Ic1) follows from (I1) (diameter of $\Delta$ is~$3$) and (I1)(i). 
We now show that for all points $p$ the set $X_i(p)$ is a subspace for $0 \leq i \leq 3$.
Since $X_0(p)=\{p\}$, $X_0(p)$ is a subspace.
Since $\Delta$ has diameter $3$, every point distinct from $p$ is either at 
distance $1$, $2$, or $3$ from $p$.
That means $X_3(p) = \Delta$.
Suppose there existed two distinct collinear points $u$ and $v$ in 
$X_j(p)$, for $j \in \{1,2\}$, with $u \perp v$, but $uv \not\in X_j(p)$.
Then we get a contradiction to either axiom (I3)(i), or axiom (I3)(ii).
Axiom (I3)(iv) implies that $X_2 (p)$ is a proper hyperplane of $\Delta$.
Axiom (I1)(ii) is equivalent to Axiom (Ic3)(a). Finally, suppose  $p$ and $q$ 
are points at distance $2$ and $q'$ is a point in $X_1(q) \cap X_2(p)$ such that 
$qq' \cap X_1(p) = \varnothing$. Then by Axiom (I1)(ii) $q^\perp\cap p^\perp$ 
is a line $L$. Also, Axiom (I3)(iii) yields a unique point $x$ collinear to both 
$p$ and $qq'$. Clearly, $x\in L$ and is unique in $X_1(p)\cap X_1(q)\cap X_1(q')$. 
This shows (Ic3)(b).

\textbf{Claim 4.} (Ic1)-(Ic3) imply (I1)-(I3).

Suppose (Ic1)-(Ic3) hold. By Claim 1, the diameter of $\Delta$ is equal to~$3$. 
By Claim~2, (I1)(iii) holds. Axiom (I1)(i) follows from (Ic1), while Axiom (I1)(ii) is equivalent to (Ic3)(a). 
Axiom (I2) follows from (Ic2), in particular from the assertion that $X_2(p)$ is a \emph{proper} 
hyperplane of $\Delta$, for all points $p$. Axiom (I3)(i) also follows from (Ic2), in particular from the 
assertion that $X_1(p)$ is a subspace of $\Delta$, for all points $p$. Similarly, (I3)(ii) also follows 
from~(Ic2). Also, Axiom (I3)(iv) follows from (Ic2), in particular from the assertion that $X_2(p)$ is a 
hyperplane of $\Delta$. It remains to show (I3)(iii). Let the point $p$ have distance~$2$ to all points 
of the line $L$ and select two points $q,q'\in L$. (Ic3)(a) yields two lines $M$, $M'$ with 
$M=p^\perp\cap q^\perp$ and $M'=p^\perp\cap q'^\perp$. A point in $p^\perp$ collinear to both 
$q$ and $q'$ has to be contained in $M\cap M'$, and every such point belongs to 
$X_1(p)\cap X_1(q)\cap X_1(q')$. Now Axiom (Ic3)(b) exactly asserts that $M\cap M'$ is a singleton. Claim~4 is proved.   
\end{proof}

Note that it is clear from our definitions that an icosahedral geometry contains planes.

\begin{defn}[{\cite[Definition 2.19]{Bus:26}}]
Let $\Delta$ be an icosahedral geometry. Then we call $\Delta$ 
\begin{enumerate}[label=(\roman*)]
\item \emph{thick} if every line is contained in at least $3$ planes.
\item \emph{thin} if every line is contained in exactly $2$ planes.
\end{enumerate}
\end{defn}

\begin{note}
According to \cite[Corollary 2.15]{Bus:26}, the planes of a thick icosahedral geometry are projective planes.
\end{note}

\section{Thick geometries of type $\Hthree$ satisfying (Int) and (PP)}\label{GeometriesOfTypeH3SatisfyingInt}

In the following, let $\Delta$ be a thick geometry of type $\Hthree$ satisfying (Int). 
Then $\Delta$ is a connected geometry of rank $3$.
By (Res), it contains residues that are geometries of type $\mathsf{A}_2$ and $\mathsf{I}_5$ --- i.e. 
generalised triangles and generalised pentagons.
By \cite[\S\S 6.1.5, Proposition 6]{Tits:81} (see also \cref{3=PP}), thick geometries of type 
$\mathsf{A}_2$ are the incidence graphs of projective planes. Throughout, we view $\Delta$ as a point-
line geometry by defining the points as the elements of type~$1$ (in the usual numbering of the 
$\Hthree$ Coxeter diagram, see e.g.~\cref{noteH3}), and the lines as the $1$-shadows of the elements of type~$2$.  In this 
view, by (LL), $\Delta$ is a partial linear space.

\begin{lem}\label{diamleq3}
$\Delta$ has a diameter not greater than $3$
\end{lem}

\begin{proof}
Suppose there were two points $p$ and $p'$ at distance $4$, and let
$$ p=p_0, L_0, p_1, L_1, p_2, L_2, p_3, L_3, p_4 =p',$$
be a sequence of points and lines such that 
each line $L_i$ contains $p_i$ and $p_{i+1}$ for $i \in \{0,1,2,3\}$.

Then the residue of $p_1$ is a generalised pentagon containing $L_0$ and $L_1$.
Hence, there exists a point $M_1$ in $\Res(p_1)$ such that $L_0 \perp M_1 \perp L_1$.
We denote the plane spanned by $L_0$ and $M_1$ in $\Delta$ by $\alpha_0$, and the plane spanned by  $L_1$ and $M_1$ by $\alpha_1$.

Similarly, in the residue of $p_3$, we can see $L_2$ and $L_3$ as points, and there exists a point $M_3$ collinear to both.
In $\Delta$, we denote the planes spanned by $L_2$ and $M_3$ and $L_3$ and $M_3$ by 
$\alpha_2$ and $\alpha_3$ respectively.

Now, in the residue of $p_2$, we see $\alpha_1$ and $\alpha_2$ as lines that are either 
disjoint or intersect.

If the lines intersected, then the planes $\alpha_1$ and $\alpha_2$ would intersect in a line 
$N$ in $\Delta$, 
and $N$ would intersect both $M_1$ and $M_3$ in a point $m_1$ and $m_3$ respectively.\footnote{$\alpha_1$ and $\alpha_2$ are projective planes and thus all lines in $\alpha_1$, and $\alpha_2$ respectively, either intersect in a point, or coincide.}
Then $p_0 \perp m_1 \perp m_3 \perp p_4$ would be a path of length $3$ between $p_0$ and $p_4$, 
contradicting our assumption.

So suppose the lines corresponding to $\alpha_1$ and $\alpha_2$ were disjoint in $\Res(p_2)$.
Then there exists a point on the line $\alpha_1$ collinear to a point on the line $\alpha_2$, 
and in $\Delta$ we could see a plane $\pi$ through $p_2$ 
such that $\pi \cap \alpha_1 =: N_1$ and $\pi \cap \alpha_2 =: N_2$ are lines.
Then $p_0 \perp (N_1 \cap M_1) \perp (N_2 \cap M_3) \perp p_4$ would be a path of length $3$ between $p_0$ and $p_4$, contradicting our assumption.
Thus, no two points in $\Delta$ can have distance $4$.
\end{proof}

\begin{lem}\label{dist2exactlyline}
Suppose $\Delta$ also satisfies \emph{(PP)}. 
In $\Delta$, points at distance $2$ exist. 
Also, every two points at distance $2$ contain exactly a line in the intersection of their perps, 
and every triangle is contained in a plane. Every quadrangle is contained in the union of two planes.
\end{lem}

\begin{proof}
\textbf{(I)}  We first show that every triangle in $\Delta$ is contained in a projective plane.
Suppose a point $p$ is collinear to two collinear points $q,r$ and suppose that $p,q,r$ are not contained 
in a common plane. Then (PP) implies that $p^\perp\cap q^\perp$ is contained in a line. Certainly, 
$r\in p^\perp\cap q^\perp$. In $\Res(r)$, the lines $rp$ and $rq$ are points of a generalised pentagon at 
mutual distance $2$. Hence there exist unique planes $\alpha\supseteq rp$ and $\beta\supseteq rq$ 
intersecting in a line $L$. Consequently $L=p^\perp\cap q^\perp$. But, since lines are thick, there exists 
some point $x\in pq\setminus\{p,q\}$. By (PP), we have $x\in L$. This implies, using (LL) again, that 
$\alpha=\beta$, a contradiction.

\textbf{(II)} Now we show that two points at distance $2$ exist. In particular, if $\alpha$ and $\beta$ are 
planes through a common line $L$, then each point $p\in\alpha\setminus L$ is at distance~$2$ from 
each point of $\beta\setminus L$.

Indeed, suppose, with the notation just used, that $p\perp q$, with  $p\in\alpha\setminus L$ and  
$q\in\beta\setminus L$. Pick $x\in L$ arbitrarily. Then $p,q,x$ form a triangle (using (LL) we see that 
they are clearly not contained in a common line).  By (I) above, $p,q,x$ are contained in a common 
plane $\pi$. Then $\pi,px,\alpha,L,\beta,qx,\pi$ form a triangle in the generalised pentagon $\Res(x)$, a 
contradiction.

We can now finish the proof of the lemma. Let $p,q$ be points at distance~$2$. Then there exists some 
point $x\in p^\perp\cap q^\perp$. Since $p,q,x$ are not contained in a common plane---$p$ and $q$ are 
not even contained in a common line---we find, as in (I) above using $\Res(x)$, a line $L$ through $x$ 
collinear to both $p$ and $q$. Then (PP) implies $L=p^\perp\cap q^\perp$ and the lemma is proved. 
\end{proof}

\begin{coro}\label{dist1subspace}
Suppose $\Delta$ satisfies \emph{(PP)}. 
Then for every point $p \in \Delta$, $X_1(p)$ is a subspace.
\end{coro}

\begin{proof}
This is an immediate consequence of the fact that every triangle is contained in a projective plane.
\end{proof}

\begin{lem}\label{findOppPoint}
Suppose $\Delta$ satisfies \emph{(PP)}. 
Let $\alpha$ and $\beta$ be two planes that intersect in a line $L$.
Let $p \in \alpha \setminus L$ and $q \in \beta \setminus L$ be two points at distance two.
Let $r$ be a point contained in a line $K$ through $q$ such that
the point corresponding to $K$ in $\Res(q)$ has distance two to every point of the
line corresponding to $\<q,L\>$ in $\Res(q)$.
Then $p$ and $r$ are at distance~$3$.  
\end{lem}

\begin{proof}
Let $p$ be a point in $\Delta$, and let $q,\alpha,\beta,L,K$ and $r$ be as described. 
Then, by (PP), $r$ is not collinear to $p$, as $r\notin L$. We show that the assumption 
that the distance between $r$ and $p$ is $2$ leads to a contradiction. Indeed, in that case, 
(PP) yields a line $N=p^\perp\cap r^\perp$. Pick $z\in L$ arbitrarily. In $\Res(q)$, 
we find a point collinear to $K$ and $qz$; that point corresponds to a line $M$ through $q$. 
Then $M\cap N=\varnothing$ as a point in the intersection would yield a point in 
$q^\perp\cap p^\perp$ not in $L$, contradicting (PP). Looking in $\Res(r)$, 
we see that, by the properties of a generalised pentagon, there exists a point 
$y\in M$ collinear to a point $x\in N$ (and $x,y,r$ are contained in a plane). 

There are two possibilities. If $x\perp z$, then the points $x,y,z$ are contained in a plane. But then 
$yx,yz,yq,yr, yx$ defines a proper quadrangle in $\Res(y)$, a contradiction. If $x\not\perp z$, then by 
(PP), $x^\perp\cap z^\perp$ is contained in a line. This implies $p\perp y$, and so 
$y\in p^\perp\cap q^\perp=L$, clearly a contradiction again. 

Since both possibilities lead to a contradiction, we conclude that the distance between $p$ and $r$ is $3$.
\end{proof}

\begin{coro}\label{existOppositePoints}
Suppose $\Delta$ satisfies \emph{(PP)}. 
Then $X_3(p) \neq \varnothing$, for every $p \in \Delta$. 
\end{coro}

\begin{proof}
This follows immediately from Lemma \ref{dist2exactlyline} and Lemma \ref{findOppPoint}.
\end{proof}

\begin{lem}\label{dist2subspace}
Suppose $\Delta$ satisfies \emph{(PP)}. 
Then, for every point $p$ in $\Delta$, the set $X_2(p)$ is a subspace.
\end{lem}

\begin{proof}
Let $x$ and $y$ be two collinear points in $X_2(p)$.
We have to show that the line $xy$ is also contained in $X_2(p)$.

If $p$ is collinear to either $x$ or $y$, then the assertion is clear.
So suppose $p$ has distance $2$ to both $x$ and $y$.
\Cref{dist2exactlyline} yields lines $J_1 := p^{\perp} \cap x^{\perp}$ and 
$J_2 := p^{\perp} \cap y^{\perp}$. 
If $J_1$ and $J_2$ have a point $c$ in common, then, by \cref{dist1subspace}, 
each point of $xy$ is at distance at most~$1$ from $c$ and hence at distance at most $2$ from $p$. 
Hence we may assume $J_1\cap J_2=\varnothing$. In $\Res(p)$, 
the planes $\<p,J_1\>$ and $\<p,J_2\>$ are disjoint lines; hence there is a line intersecting both.  
This gives rise to collinear points $a\in J_1$ and $b\in J_2$. 
Then we obtain the quadrangle $[a,b,y,x]$, which, by \cref{dist2exactlyline}, 
has to be contained in the union of two planes.
This means that either $a\perp y$, or $b\perp x$. 
In both cases we found a point ($a$ or $b$, respectively) collinear to $p$ which is collinear to both 
$x$ and $y$, and hence, by \cref{dist1subspace}, to all points of $xy$. This concludes the proof of the 
lemma.  
\end{proof}

\begin{lem}\label{diamexactly3}
If $\Delta$ satisfies \emph{(PP)}, then, for each point $p$ of $\Delta$, the subspace $X_2(p)$ 
is a geometric hyperplane.
\end{lem}

\begin{proof}
Suppose $\Delta$ satisfies (PP).
Let $L$ be a line containing a point $x$ at distance $3$ from $p$. 
We have to show that $L$ contains a point at distance~$2$ from $p$. 
Pick $a\in X_1(x)\cap X_2(p)$ arbitrarily. Set $K:=p^\perp\cap a^\perp$. If $a\perp L$, then, 
since $\Res(a)$ is a generalised pentagon, there exist collinear points $k\in K$ and $\ell\in L$. 
Then $\ell\in X_2(p)$ and we are done. 

Suppose now that $a$ is not collinear to $L$. Then there exists a line $M$ collinear to $a$ and 
contained in a plane together with $L$. Applying the argument of the previous paragraph to 
$M$ instead of $L$ yields a point $m\in M$ contained in $X_2(p)$. Now we can interchange 
the roles of $a$ and $m$ in the previous paragraph and obtain a point $\ell\in L$ 
at distance $2$ from $p$. 
\end{proof}

\begin{lem}\label{Ic3}
Suppose $\Delta$ satisfies \emph{(PP)}. For any two opposite points $p$ and $q$, the subspace 
$X_1(p) \cap X_2(q)$ is a generalised pentagon.
\end{lem}

\begin{proof}
Let $p$ and $q$ be two points at distance $3$. By \cref{diamexactly3}, each line $L$ through $p$ 
contains a unique point $x_L\in X_2(q)$. We show that the mapping $\rho:L\mapsto x_L$ induces an 
isomorphism (as point-line geometries) of $\Res(p)$ onto $X_1(p)\cap X_2(q)$. 

By (LL), $\rho$ is injective, and it is surjective by the definition of $X_1(p)$. It remains to show 
that it induces a bijection from the set of planes through $p$ to the set of lines in 
$X_1(p)\cap X_2(q)$. For a plane $\alpha$ through $p$, the set $X_2(q)\cap\alpha$ is a line since lines 
are the only  subspaces of $\alpha$ containing a unique point on each line through $p$. Hence the 
image under $\rho$ of a line of $\Res(p)$ is a line of $X_1(p)\cap X_2(q)$. Since by (LL) and 
\cref{dist2exactlyline}, each line all of whose points are collinear to $p$ is contained in a plane with $p$, 
the map $\rho$ acting on the lines of $\Res(p)$ is surjective onto the set of lines in 
$X_1(p)\cap X_2(q)$. It is injective as it is injective on the point set. 
\end{proof}

We can now prove the thick case of \cref{mainresultB}.

\begin{theorem}\label{B'}
A thick geometry of type $\Hthree$ satisfying \emph{(Int)}---or, equivalently, \emph{(LL)} and \emph{(O)}---and \emph{(PP)} 
is a thick icosahedral geometry.
\end{theorem}

\begin{proof}\
\begin{itemize}[leftmargin=1em]
\item Property (Ic1) follows from (LL) and Lemma \ref{diamleq3}.
\item Property (Ic2) follows from Corollary \ref{dist1subspace} and Lemma \ref{diamexactly3}.
\item Property (Ic3)(a) follows from Lemma \ref{dist2exactlyline}.
\item Property (Ic3)(b): 
Let $p$ and $q$ be two points at distance $2$ and $q'$ a point in $X_1(q) \cap X_2(p)$ such that $qq' \cap X_1(p) = \varnothing$.
Denote the line $p^{\perp} \cap q^{\perp}$ by $L$ and denote the line $qq'$ by $M$.
In $\Res(q)$ we can see $\<q,L\>$ as a line and $M$ as a point.
Since $M \cap X_1(p) = \varnothing$, the point corresponding to $M$ in $\Res(q)$ is not contained in the line corresponding to $\<q,L\>$ in $\Res(q)$.

Suppose $q'$ were collinear to all points of $L$.
Then $\<q,L\>$  and $M$ would span a triangle in $\Res(q)$, contradicting the fact that $\Res(q)$ is a generalised pentagon.
Thus, \[|X_1(p) \cap X_1(q) \cap X_1(q')| \leq 1.\]

Note that $M$, as a point of $\Res(q)$,  cannot have distance $2$ to all points of the line corresponding to $\<q,L\>$, since otherwise it would follow with Lemma \ref{findOppPoint} that $q'$ and $p$ are opposite.
Therefore, $M$ has to be collinear to a point of $\<q,L\>$ that we denote by $N$.
In $\Delta$ that means that $N$ is a line in $\<q,L\>$ which is also contained in a common plane with $M$.
Hence, $q'$ is collinear to the point $L\cap N$ of $L$, and it follows that 
    \[|X_1(p) \cap X_1(q) \cap X_1(q')| = 1.\]
\end{itemize}
\end{proof}

\begin{coro}
Geometries of type $\Hthree$ satisfying \emph{(Int)} and \emph{(PP)} do not exist.
\end{coro}

\begin{proof}
This follows directly from \cite[Corollary 5.2]{Bus:26}.
\end{proof}

\section{Thick geometries of type $\Hthree$ satisfying (Int) that are not buildings}\label{sectionThick}

We construct a thick geometry of type $\Hthree$ satisfying (Int) that is not a building---hence necessarily not satisfying (PP). 
To that end, we first introduce some terminology and notation from graph theory. 

\begin{defn}
Let $\Gamma$ be a graph.
\begin{itemize}[leftmargin=1em]
\item A \emph{coclique} in $\Gamma$ is a set of vertices which are pairwise non-adjacent.  
\item If the set of vertices of $\Gamma$ can be partitioned into three cocliques, 
we say that $\Gamma$ is \emph{tripartite}.
\item We denote the adjacency relation between vertices in $\Gamma$ by $\sim$, 
and we write $v\sim w$ if two vertices $v$ and $w$ are adjacent. 
If two vertices are adjacent, we call them \emph{neighbours}.
\item For a vertex $v$ of $\Gamma$, we denote the graph induced on the neighbours of $v$ by~$\Gamma(v)$. 
\item We denote a tripartite graph with corresponding cocliques $V_1,V_2,V_3$ by $(V_1,V_2,V_3;\sim)$. 
\end{itemize}
\end{defn}

\begin{num}\label{freeconstruction}\textbf{Free Construction.}\end{num}

In the following, we explain the method of \emph{free construction} 
and apply it first to generalised pentagons to make \cref{construction} easier to follow. 
A free construction process always begins with an initial graph, which may potentially form part of a geometry that we wish to construct, but which has a larger diameter.

For instance, to construct a generalised pentagon, we begin with a bipartite graph $\Gamma_0$ with girth at least $10$ and diameter at least $6$, such as the incidence graph of an ordinary hexagon.

We construct a graph $\Gamma_1$ containing $\Gamma_0$ according to the following rule: 

\begin{indentedparagraph}{}
Whenever two vertices $v,w$ of $\Gamma_0$ are at distance $6$ from one another, 
there is a path
\[ 
v\sim v_1\sim v_2\sim v_3\sim w \text{ in } \Gamma_1,
\] 
where $v_1, v_2$ and $v_3$ are new vertices not belonging to $\Gamma_0$. 
\end{indentedparagraph}

Then, by induction, we construct $\Gamma_{k+1}$ from $\Gamma_k$ according to the same rule, 
for every natural number $k$. 
In the limit (or, equivalently, as the infinite union) we obtain the incidence graph of a generalised pentagon, $\Gamma_\infty$. 


\begin{defn}
Let $\Gamma$ be a graph of girth at least $2n$, $n\geq 3$. 
If $\Gamma$ is not a generalised $n$-gon, and the free construction process outlined in \cite{Tits:77} produces a thick generalised $n$-gon $\Gamma'$, 
then we say that $\Gamma'$ is the \emph{free $n$-closure} of $\Gamma$,
and we call $\Gamma'$ a \emph{free generalised $n$-gon}.
\end{defn}

We are now going to do a similar thing for a geometry of type $\Hthree$. 
The rule will be slightly more involved, but the principle remains the same.

\begin{construction}\label{construction}
Let $\Gamma^0=(V_1^0,V_2^0,V_3^0;\sim)$ be a finite tripartite graph such that the girth of 
$\Gamma^0(v)$ is at least $10$, equal to $4$, and at least $6$, for $v\in V_1^0, V_2^0,V_3^0$, respectively. 
Suppose that 
\begin{itemize}[leftmargin=1em] \setlength\itemsep{0em}
\item the free $5$-closure of $\Gamma^0(v)$ is a free generalised pentagon for each $v\in V_1^0$,
\item the free $3$-closure of $\Gamma^0(v)$ is a free projective plane for each $v\in V_3^0$, 
\item $\Gamma^0$ satisfies the following property (*):
\begin{itemize}
\item[(*)] Each pair of vertices of $V^0_2$ adjacent to a common vertex of $V^0_3$ \newline
 is also adjacent to a common vertex of $V^0_1$.
\end{itemize}
\end{itemize}

We now define the graph $\Gamma^k=(V_1^k,V_2^k,V_3^k;\sim)$, for each $k\in\N$, by induction on 
$k$ as follows. We initially set $V_j^k=V^{k-1}_j$, for $j=1,2,3$ and add vertices to $V_j^k$ as 
described below.

For each vertex $v\in V^{k-1}_1$, we add the following vertices and edges (and ``A'' stands for ``Addition''). 

\begin{compactenum}[({A}1)]
\item Let $w,w'$ be a pair of vertices in $V^{k-1}_2$ both adjacent to $v$, and 
not adjacent to a common 
vertex of $V_3^{k-1}$. Then we add two new vertices $z,z'$ to $V^{k}_3$, both adjacent to $v$, and a 
new vertex $u\in V^{k}_2$ with $w\sim z\sim u\sim z'\sim w'$. We connect $z$ and $z'$ with all 
vertices of $V^{k-1}_1$ that are adjacent to $w$ and $w'$, respectively. 
Furthermore, we define new vertices 
$a_1,a_2\in V^k_1$ both adjacent to both $u$ and $z$, and we add vertices 
$b_1,b_2,b_1',b_2',c_1,c_2$ to $V^k_2$ such that $z'\sim b_j'\sim a_j\sim b_j\sim z$, $a_j\sim c_j$, 
$j=1,2$.

Note that the girth of the neighbour graph of the added vertex $u$ is equal to $4$. 

We call this procedure \emph{addition at $v$}. 

\item Now let $x,x'$ be a pair of vertices in $V^{k-1}_3$ both adjacent to $v$, and not 
adjacent to a common 
vertex of $V_2^{k-1}$. Then we add vertices $y,y'$ to $V^k_2$, adjacent to $x,x'$, respectively, and we 
add a vertex $p$ to $V^k_3$ adjacent to all of $v,y,y'$. We also add vertices $q$ and $q'$ to $V^k_2$, 
adjacent to both $x,y$ and both $x',y'$, respectively. We then add vertices $r,r'$ to $V^k_2$ adjacent to 
both $p,q$ and both $p,q'$, respectively, and we add vertices $s,s'$ to $V^k_2$ adjacent to $q$ and 
$q'$, respectively.   

\item For each vertex $v\in V^{k-1}_3$, we perform one step in the free closure of its 
current neighbourhood, 
but, for every vertex $e$ that we add to $V^k_1$, with the extra addition in $V^k_2$ of a vertex adjacent 
to $e$. 
\end{compactenum}

We then repeat this process to define $\Gamma_{k+1}$, etc. 
\end{construction}

Next we show that the union $\Gamma=(V_1,V_2,V_3)$ of all $\Gamma_k$ 
is the incidence graph of a geometry of type $\Hthree$ satisfying (Int).

\begin{theorem}\label{A'}
There exist thick geometries of type $\Hthree$ satisfying \emph{(Int)} that are not buildings.
\end{theorem}

\begin{proof}
Consider the union $\Gamma=(V_1,V_2,V_3)$ of all $\Gamma_k$ as defined above. Set $\Delta=(V_1\cup V_2\cup V_3,\tau,\sim)$, where $\tau(v_i)=i$ if $v_i\in V_i$, $i=1,2,3$. Note first that $\Gamma$, and hence $\Delta$, is well-defined because we have a finite number of vertices at each step.

It is clear that the residue of each vertex of $V_3$ is a free projective plane.

Also, in our construction, each time a new vertex of $V_2$ is introduced, the vertices in $V_1$ adjacent 
to it are all adjacent to all vertices of $V_3$ incident with it. 
This shows that the residue of such vertex is a generalised digon 
(because each newly added vertex of $V_2$ gets new neighbours in both $V_1$ and 
$V_3$ in a next step).

Now let $v\in V_1$. Then, due to (A3) above, the residue of $v$ will be a generalised pentagon if the 
girth in the neighbourhood of any vertex of type~$1$ never drops under~$10$, that is, if we show that 
\begin{compactenum}
\item the addition of a 
vertex of $V_3$ adjacent to $v$ due to the procedure ``addition at a vertex $v'$ distinct from $v$'' does 
not create a cycle in the residue at $v$ of length shorter than $10$, 
\item adding 
a new vertex $w$ in $V_1$ due to the free closure procedure in the residue at a vertex of $V_3$ does 
not create a cycle of length at most $8$ in the residue of $w$.  
\end{compactenum}
But (1) is true because the added 
vertices adjacent to $v$ are not adjacent to any other previously defined vertex. 

Now consider (2). The vertex $w$ arises as the new vertex adjacent to two vertices $\ell_1$ and 
$\ell_2$ in $V_2$.  
By Property~(*), at least one of $\ell_1$ and $\ell_2$ do not belong to $V^0_2$, hence are 
created at a later stage. 
If $\ell_1\notin V^0_2$, then no vertex created at distance at most $2$ from $\ell_1$ is adjacent 
to any previously defined vertex. 

It is also clear that $\Delta$ satisfies (LL) as each newly defined vertex of type $2$ is adjacent to at most one already existing vertex, and, if a newly defined vertex of type $3$ is adjacent to two distinct ``old'' vertices of type~$1$, then they are both adjacent to an ``old'' vertex of type~$2$ which is also adjacent to the newly added vertex of type $3$.  Also (O) is satisfied as no two newly introduced vertices of type~$3$ are incident with the same old vertices of type $1$. Then (Int) is satisfied as follows from \cref{noteH3}. 
\end{proof}

\begin{note}
Theorem \ref{A'} proves the thick case for Theorem \ref{mainresultA}.
\end{note}

\begin{note}
The previous proof would fail if we tried to construct buildings of type $\mathsf{B}_3$ in a similar ``free'' 
way, since we would have to add a path of length $3$ between vertices in $V_2$ and $V_3$ adjacent to 
a common vertex in $V_1$, but then the added vertices are adjacent to already defined vertices that 
could destroy the wanted girth properties. 
\end{note}

\begin{note}
Perhaps the graph language is less intuitive; let us explain the previous paragraph in the language of 
incidence geometry. Then the elements of $V_1,V_2,V_3$ are called points, lines and planes, 
respectively. First suppose we construct a geometry of type $\Hthree$. The fact that we do not run 
into trouble with the girth in the residue at a point is that, when we add a plane through a line $L$, then 
all the elements of the plane we add are completely new and have no incidence relation with any 
previously defined element (except that we assume that the new points on $L$ are also incident with the 
planes through $L$, but this has no influence on the girth at other points). In contrast, if we wanted to 
construct a geometry of type $\mathsf{B}_3$, then a new plane through a line $L$ (when considering 
the residue at a point $x\in L$) contains a line (through $x$) of a previously defined plane $\pi$, and this 
can cause a shrinking of the girth in the residue of a point  $p$ on $L$, for instance if that point is 
already incident with a plane $\alpha$ that intersects $\pi$ in a line (but $\alpha$ is not incident with the 
point $x$). 
\end{note}

\section{Non-thick geometries of type $\Hthree$}\label{sectionNonThick}

We now wish to classify all non-thick geometries of type $\Hthree$ satisfying (Int), or equivalently (LL) and (O), 
up to the classification of projective planes and generalised pentagons.
This will prove both Theorem \ref{mainresultA} and Theorem \ref{mainresultB} for the non-thick case.

Throughout this section, let $\Delta=(X,\tau,*)$ be a geometry of type $\Hthree$ over the set $I=\{1,2,3\}$, as in the 
diagram below (see also \cref{noteH3}), and call elements of types $1$, $2$, and $3$, \emph{points}, \emph{lines}, and 
\emph{planes} (and no longer hyperlines), respectively. 
Note that here, \emph{planes} are not necessarily \emph{projective planes}, but only \emph{generalised 
triangles}. 

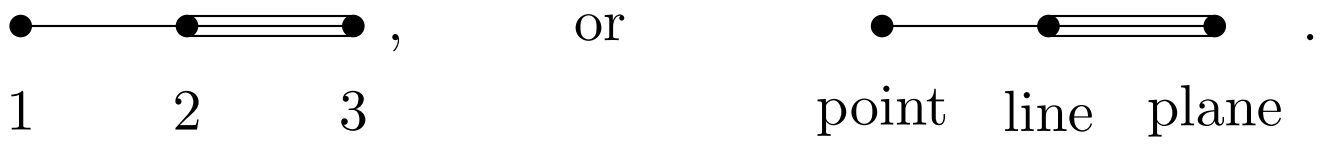
\begin{center}
\begin{tikzpicture}[scale=1.1,baseline=-0.5ex]
\node at (0,0.8) {};
\node at (0,-0.8) {};
\node [inner sep=0.8pt,outer sep=0.8pt] at (-2,0) (2) {$\bullet$};
\node [inner sep=0.8pt,outer sep=0.8pt] at (-1,0) (4) {$\bullet$};
\node [inner sep=0.8pt,outer sep=0.8pt] at (0,0) (5) {$\bullet$};
\draw (-2,0.01)--(0,0.01);
\draw (-1,0.07)--(0,0.07);
\draw (-1,-0.05)--(0,-0.05);
\node at (-2,-0.5) {1};
\node at (-1,-0.5) {2};
\node at (0,-0.5) {3};
\end{tikzpicture}, \hspace{1cm}or\hspace{1cm} 
\begin{tikzpicture}[scale=1.1,baseline=-0.5ex]
\node at (0,0.8) {};
\node at (0,-0.8) {};
\node [inner sep=0.8pt,outer sep=0.8pt] at (-2,0) (2) {$\bullet$};
\node [inner sep=0.8pt,outer sep=0.8pt] at (-1,0) (4) {$\bullet$};
\node [inner sep=0.8pt,outer sep=0.8pt] at (0,0) (5) {$\bullet$};
\draw (-2,0.01)--(0,0.01);
\draw (-1,0.07)--(0,0.07);
\draw (-1,-0.05)--(0,-0.05);
\node at (-2,-0.5) {point};
\node at (-1,-0.5) {line};
\node at (0,-0.5) {plane};
\end{tikzpicture}. 
\end{center}
Set $X=X_1\cup X_2\cup X_3$, where $X_i$ is the set of all vertices of type $i\in\{1,2,3\}$. We start with proving a criterion for thickness that we borrow from the theory of buildings, see Scharlau's remark after Proposition~$1$ in \cite{Sch:87}.

\begin{lem}\label{claim***}
Suppose that $\Delta$ contains a chamber $C$, all of whose panels are thick. 
Then $\Delta$ is itself thick. 
\end{lem}

\begin{proof}
Indeed, set $C=\{p,L,\alpha\}$, where $p\in X_1$, $L\in X_2$ and $\alpha\in X_3$. 
Let $C'$ be a chamber adjacent to $C$. 
We show that all panels of $C'$ are also thick. 
We consider three cases.
\begin{compactenum}[$(1)$]
\item \emph{Suppose $C'=\{p',L,\alpha\}$, $p'\neq p$.} 
Then, since every plane incident with both $p$ and $L$ is also incident with both $p'$ and $L$, the panel $\{p',L\}$ is thick. 
Since in $\alpha$ both the point $p$ and the line $L$ are thick elements, $\alpha$ is a thick generalised triangle, that is, a projective plane. 
Hence $\{p',\alpha\}$ is a thick panel. 
Evidently, $\{L,\alpha\}$ is a thick panel, and we conclude that all panels of $C'$ are thick.
\item \emph{Suppose $C'=\{p,L',\alpha\}$, $L'\neq L$.} 
Since in $\Res_\Delta(p)$ the elements $L$ and $\alpha$ are thick incident elements, the generalised pentagon $\Res_\Delta(p)$ is thick, and so $L'$ is also a thick element in it. 
It follows that $\{p,L'\}$ is a thick panel. 
Since, by (1), $\alpha$ is a projective plane, the panels $\{p,\alpha\}$ and $\{L',\alpha\}$ are thick.
\item \emph{Suppose $C'=\{p,L,\alpha'\}$, $\alpha'\neq\alpha$.} 
This is similar to (1), interchanging the roles of types 1 and 3, and taking into account that a generalised $n$-gon is thick if, and only if, it contains a thick point incident with a thick line.
\end{compactenum}
Hence all panels of each chamber adjacent to $C$ are thick. 
By connectivity, all panels are thick.
\end{proof}

In the next lemmata, we will use the following terminology from incidence geometry, in particular from the theory of generalised $n$-gons (see Chapter~1 of \cite{Mal:98}).

\begin{defn}\label{defss}
\begin{compactenum}[$(i)$]
\item We call elements of a generalised $m$-gon \emph{opposite} if they are at distance $m$ in the 
incidence graph. 
\item An element of $\Delta$ will be called \emph{thick} if its residue is a thick 
geometry; for a plane (an element of type~$3$), this means its residue is a projective plane, and for a point this means its residue is a thick generalised pentagon. 
\item A \emph{duality} of a generalised $m$-gon is an automorphism of its incidence graph that 
interchanges points and lines (when we view the generalised $m$-gon as a point-line geometry). 
\item A \emph{polarity} is a duality of order~$2$. It is called \emph{anisotropic} if it maps each element to an opposite element.  
\end{compactenum}
\end{defn}

Recall also from \cite[\S1.2]{Tits:76a} (see also \cite[Theorem~1.6.2]{Mal:98} for a more complete statement) that a non-thick non-thin generalised pentagon contains one thick line $L$ and one thick point $p$ such that $L$ and $p$ are opposite. A point is either equal to $p$, collinear with $p$, or incident with $L$. In particular, any two 
points not collinear to $p$ are collinear and incident with $L$. Also, every ordinary pentagon (or, in building-theoretic terms, every apartment) contains both $p$ and $L$. 


In the proof of the next lemma, we always use thickness of lines \emph{inside a residue}, hence meaning it contains at least three points if we consider the line inside a plane, and contained in at least three planes if the line is considered as a point of a point residue. Note also that we use thickness of points in planes (meaning, there are at least three lines through the point in the plane) and thickness of points in the whole geometry (meaning the residue of the point, say $x$, is a thick generalised pentagon---the points of this geometry $\Res_\Delta(x)$ are the lines through $x$ and the lines are the planes through $x$). The context should make it clear which we mean. 

\begin{lem} \label{Case1}
Suppose $\Delta$ is non-thick and satisfies \emph{(LL)}. Suppose $p\in X_1$ is a thick point. Then either $\Delta$ contains exactly two thick points and is a weak building of type $\Hthree$, or $p$ is the unique thick point and $\Delta$ is not a building but is a quotient of a weak building which contains exactly two thick points. In the latter case, $\Delta$ is uniquely defined by an anisotropic polarity of a thick generalised pentagon.  
\end{lem}

\begin{proof} 
\textbf{Claim 1.}
First we claim that all lines through 
$p$ contain exactly two points.

Indeed, let $L$ be any line through $p$ and let $\alpha$ be any plane through $L$. 

In $\Res(p)$ the plane $\alpha$ corresponds to a line containing a point corresponding to the line $L$.
Since $\Res(p)$ is a thick generalised pentagon, the point corresponding to $L$ in $\Res(p)$ is on at least $3$ lines, implying that the panel $\{p,L\}$ of $\Delta$ is thick.
The line corresponding to $\alpha$ contains at least $3$ points, implying that the panel $\{p,\alpha\}$ of $\Delta$ is thick. 

If $L$ contained at least~$3$ points, then the panel $\{L,\alpha\}$ would also be thick, contradicting Lemma \ref{claim***}.
This proves Claim 1.

For each line $L$ through $p$, denote by $x_L$ the unique point on $L$ other than $p$. 

\textbf{Claim 2.}
We claim that $\Res_\Delta(x_L)$ is a non-thick generalised pentagon. 

Because exactly the same planes incident with $\{p,L\}$ are incident with $\{x_L,L\}$,
the fact that $\{p,L\}$ is thick, implies that $\{x_L,L\}$ is thick.
Thus, the line $L$ defines a thick point of $\Res_\Delta(x_L)$. 

Suppose there were a thick line of $\Res(x_L)$ incident with the point in $\Res(x_L)$ corresponding to $L$. 
Then this line corresponds to a plane in $\Delta$, which we call $\pi$. 
Since $\pi$ corresponds to a thick line in $\Res(x_L)$, there are at least $3$ lines through $x_L$ in $\pi$. 
Hence every line in $\pi$ through $p$ different from $px_L$ contains at least $3$ (intersection) points, contradicting Claim 1. 
This proves Claim 2.

\textbf{(I)} We will now describe all points, lines and planes of $\Delta$.

Let $K$ be a line through $x_L$ different from $L$ but contained in a common plane with $L$.
Since $p$ is thick and contained in a plane with $K$, it follows that $K$ contains at least three points.
Furthermore, it follows from Claim 2 that there is a unique plane $\alpha_K$ through $K$ distinct from $\langle p,K\rangle$,
and that the line corresponding to the plane $\alpha_K$ in $\Res_\Delta(x_L)$ contains exactly two points. 
This implies that $x_L$, and similarly every other point on $K$, is a thin point of $\alpha_K$. 
Since $\alpha_K$ is non-thick, it contains a unique thick line and a unique thick point,
and it follows that $\alpha_K$ contains a unique point $y_K \not\in K$.

Let $K'$ be another line through $x_L$ not containing $p$ but contained in a common plane with $L$. 
Let $\alpha_{K'}$ be the unique plane through $K'$ distinct from $\langle p,K'\rangle$, and let $y_{K'}$ be the unique thick point in $\alpha_{K'} \setminus K'$.
Then, since $\Res_\Delta(x_L)$ is non-thick, the lines $x_L y_K$ and $x_L y_{K'}$ are coplanar, 
say contained in the plane $\beta_L$. 

As $K''$ ranges over all lines through $x_L$ not containing $p$, 
we see the lines $x_Ly_{K''}$ run through all lines of $\beta_L$ through $x_L$. 
Since each such line is thin in $\beta_L$, the points $y_{K''}$ form the line 
$y_Ky_{K'}$, which we denote by $A_L$.

Now we consider $\Res_\Delta(y_K)$. Since there are exactly two planes through the line 
$x_L y_K$ (as one sees in the non-thick generalised pentagon $\Res_\Delta(x_L)$), the 
residue $\Res_\Delta(y_K)$ is non-thick. Since $K$ contains at least three points, the line of 
$\Res_\Delta(y_K)$ corresponding to $\alpha_K$ is thick. It follows that there is a unique plane $\pi_L$ 
through $A_L$, and, as before, the plane $\pi_L$ contains a unique point $q$ off $A_L$. 

Note that, for any line $L'=\{p,x_{L'}\}$ in $\langle p,K\rangle$, the unique plane $\pi_{L'}$ also contains $q$. 
Moreover, $q$ is collinear to each point $y_{K'}$, with $K'$ as above. 
We conclude that $q$ is contained in the plane $\pi_M$, for each line $M$ through $p$. 

Then $\Res_\Delta(q)$ consists of all planes $\pi_M$ and lines $\{q,y_K\}$, 
for $K$ ranging over the set of lines collinear to $p$. 
It follows that we have described all points, lines and planes of $\Delta$.

\textbf{(II)} Now there are two possibilities: either $p=q$ or $p\neq q$. 

\textbf{Case $\boldsymbol{p\neq q}$.}
We first claim that $p$ and $q$ are at distance~$3$ in the incidence graph. 
\begin{itemize}[leftmargin=1em] \setlength\itemsep{0em}
\item Indeed, they cannot be at greater distance, since $p\perp x_L\perp A_L\perp q$ contains many paths of length $3$ joining $p$ to $q$. 
\item Suppose that $p$ and $q$ are collinear. 
Without loss of generality, we may assume $q\in L$, hence $q=x_L$. 
This contradicts the fact that, with the above notation, there are only two planes through the line $K$. 
\item Suppose that $p$ and $q$ are at distance $2$, and let, without loss of generality, $x_L$ be a point 
collinear to both. 
Then the lines $L$ and $q x_L$ define two distinct thick points in 
$\Res_\Delta(x_L)$, implying that $\Res_\Delta(x_L)$ is thick, a contradiction. 
\end{itemize}
Hence the claim is proved. 

Thus $q$ and $p$ are at distance~$3$, and the geometry is uniquely determined by the 
generalised pentagon $\Res_\Delta(p)$. 
It is easy to check that $\Delta$ defines a building, in which every apartment contains both $p$ and $q$, 
and such an apartment is completely and unambiguously defined by an ordinary pentagon in $\Res_\Delta(p)$ together with the elements $x_L,K,\alpha_K,\beta_L$ and $A_L$, with the above notation, for $L$ a point of the ordinary pentagon and $K$ a line of $\Delta$ collinear to $p$ such that $\langle p,K\rangle$ corresponds to a line of the ordinary pentagon.

\textbf{Case $\boldsymbol{p= q}$.}
If $p=q$, then every point $y_K$ coincides with some point $x_L$. 
But since the lines of $\alpha_K$ through $y_K$ are all thin in that plane, Condition (LL) implies that $x_L$ cannot be collinear to some point of $K$. 
It follows that the mapping $\langle p,K\rangle\mapsto L$ (if $y_K=x_L$) maps every element to an opposite element. 
Moreover, since each line through $y_K$ not intersecting $K$ lies in a plane with $\{x_L,p\}$, 
we deduce that, for each line $M$ through $x_L$ and not through $p$, the point $y_M$ 
coincides with some point on $K$. 
We conclude that the aforementioned duality is in fact a polarity, which is anisotropic (see \cref{defss}$(iv)$).

\textbf{(III)} Conversely, each thick generalised pentagon $\Pi$ admitting an anisotropic polarity $\rho$ gives rise to 
a geometry $\Delta(\Pi)=(X,\tau,*)$ of type $\Hthree$ over $\{1,2,3\}$ satisfying (LL), but not 
coming from a building, as follows. The elements of type $1$ are the points of $\Pi$ together with a 
symbol $\infty$. Lines (elements of type $2$) are of three types:
\begin{compactenum}[(L1)]
\item lines $\{\infty,x\}$ of size $2$, for $x$ a point of $\Pi$;
\item the lines of $\Pi$;
\item lines $\{x,y\}$ of size~$2$, with $y\in x^\rho$ (which is equivalent to $x\in y^\rho$, since $\rho$ is a polarity).
\end{compactenum}
Planes are of two types: 
\begin{compactenum}[(P1)]
\item planes $\{\infty\}\cup L$, with $L$ a line of $\Pi$, 
furnished with the lines above contained in it;  
\item planes $\{x\}\cup x^\rho$, with $x$ a point of $\Pi$, 
furnished with the lines above contained in it.
\end{compactenum}
One can see that this indeed defines a geometry of type $\Hthree$ satisfying (LL). 
The residue at $\infty$ is $\Pi$; the residues at the other points $x$ are non-thick generalised pentagons with 
thick line $\langle x,x^\rho\rangle$ and thick point $\{x,\infty\}$, as one can check explicitly.

Moreover, it is clear from our construction that $\Delta(\Pi)$ is a quotient of a building of type 
$\Hthree$ by a group of order~$2$ and the lemma is proved. 
\end{proof}

\begin{lem}\label{Case2} Suppose $\Delta$ is non-thick and satisfies \emph{(LL)}. Suppose 
$\pi\in X_3$ is a thick plane. Then either $\Delta$ contains exactly two thick planes and is a weak 
building of type $\Hthree$, or $\pi$ is the unique thick plane and $\Delta$ is not a building but is a 
quotient of a weak building which contains exactly two thick planes by a group of order~$2$. In the latter 
case, $\Delta$ is uniquely defined by an anisotropic polarity of a(ny) projective plane.  
\end{lem}

\begin{proof} Since, in the situation of \cref{Case1}, no thick 
plane appeared in the construction, there is no thick point in $\Delta$. Let $P$ be the point set of $\pi$ 
and $\cL$ its line set. For each $x\in P$, the residue $\Res_\Delta(x)$ is a non-thick generalised 
pentagon (as just pointed out, or as follows from Lemma \ref{claim***}) with a thick line (corresponding 
to $\pi$), and hence a unique thick point, say corresponding to the line $L_x$ of $\Delta$ containing 
$x$. 

By the structure of the non-thick generalised pentagon $\Res_\Delta(x)$, for each line $K\in\cL$ 
through $x$ there exists a unique plane $\alpha_K$ containing a unique line $L_{K,x}$ through $x$ 
coplanar to $L_x$; say contained in the plane $\beta_{K,x}\supseteq\{p_K\}\cup L_x$. The point $x$ is 
thin in $\alpha_K$; likewise every point on $K$ is thin in $\alpha_K$. Hence $\alpha_K$ contains a 
unique point $p_K$ off $K$. The plane $\beta_{K,x}$ is thin, since $\Res_\Delta(p_K)$ is non-thick and 
$\alpha_K$ corresponds to a thick line of it; hence $\beta_{K,x}$ corresponds to a thin line, and 
therefore the line $L_x$ has only two points, $x$ and, say, $p_x$.

Now, $\Res_\Delta(p_x)$ is a non-thick generalised pentagon with a thick point corresponding to $L_x$. 
Hence there is a unique plane $\gamma_{K,x}$ through $\{p_x,p_K\}$ having a unique line through 
$p_x$, which happens to be contained in the plane $\delta_x$ through $p_x$ corresponding to the thick 
line of $\Res_\Delta(p_x)$. 

Considering $\Res_\Delta(p_K)$, we see that the unique line through $p_x$ 
in $\gamma_{K,x}$ contains exactly two points, $p_x$ and, say, $q_K$. Then the line $\{p_K,q_K\}$ is 
the unique line through $p_K$ corresponding to a thick point of $\Res_\Delta(p_K)$. Hence the point 
$q_K$, as our notation already implied, depends only on $K$. 

Since the line $\{p_x,q_K\}$ contains only 
two points, the plane $\delta_x$ contains a unique thick line, say $M_x$ (depending only on $x$). 

Hence we have a set of points $\{q_K\mid K\in\cL\}$ and a set of lines $\{M_x\mid x\in P\}$, with 
$q_K\in M_x$ if $x\in M$. This implies that these points and lines form, respectively, the point set and 
line set of a thick plane $\pi'$ of $\Delta$. 

This can also be seen by considering $\Res_\Delta(q_K)$, 
where we know that the line $\{q_K,p_K\}$ corresponds to a thick point, and hence the lines $M_y$, 
$y\in K$, must belong, as points of $\Res_\Delta(q_K)$, to the unique thick line, and hence to the plane 
$\pi'$. There are no further elements in $\Delta$.

We again have two possibilities: $\pi=\pi'$ or $\pi\neq\pi'$. 

\textbf{Case $\boldsymbol{\pi=\pi'}$.}
If $\pi=\pi'$, then each point $q_K$, $K\in\cL$, coincides with some point $x\in P$, and, similarly as in Case~1, we can show that the mapping $\cL\to P:K\to x$ extends to an anisotropic polarity $\rho$. 
Every projective plane $\Pi=(P,\cL)$ admitting an anisotropic polarity gives rise to such a geometry $\Delta(\Pi)$ of type $\Hthree$ satisfying (Int), as follows. 
The points of $\Delta(\Pi)$ are the points of $\Pi$ together with the symbols $p_x$, for all $x\in P$. 
The lines are of four types:
\begin{compactenum}[(L1)]
\item Elements of $\cL$ (these are the only lines of size at least~$3$);
\item lines $\{x,p_x\}$, $x\in P$;
\item lines $\{x,p_y\}$, $x,y\in P$, with $x\in y^\rho$;
\item lines $\{p_x,p_y\}$, $x,y\in P$, with $y\in x^\rho$ 
(which is equivalent to $x\in y^\rho$, since $\rho$ is a polarity).
\end{compactenum}
Planes are of three types: 
\begin{compactenum}[(P1)]
\item the plane $\Pi$; 
\item the planes $x^\rho\cup\{p_x\}$, $x\in P$; 
\item the planes $\{x,p_x,p_y\}$, $x,y\in P$, with $x\in y^\rho$.
\end{compactenum}

\textbf{Case $\boldsymbol{\pi \neq \pi'}$.}
Now suppose $\pi\neq\pi'$. First, we note that $\pi\cap\pi'=\varnothing$, since the residue of a point in 
the intersection would have two thick lines, giving rise to a thick generalised pentagon, contradicting 
Case~1. We now claim that no point of $\pi$ is collinear to any point of $\pi'$. Indeed, suppose $x\in\pi$ 
is collinear to $x'\in\pi'$. There are two possibilities.

\emph{Suppose the line $x x'$ is contained in at least three planes.} Then 
$x x'$ is opposite $\pi$ in $\Res_\Delta(x)$, and $x x'$ is opposite $\pi'$ in 
$\Res_\Delta(x')$. It follows, by the structure of non-thick generalised pentagons, that there are planes 
$\alpha,\beta,\alpha'$ such that $\alpha$ intersects $\pi$ in a line through $x$ and does not contain 
$x'$, $\alpha'$ intersects $\pi'$ in a line through $x'$ and does not contain $x$, and $\beta$ intersects 
both $\alpha$ and $\alpha'$ in lines through $x$ and $x'$, respectively. The latter two lines intersect in a 
point $y$. Now $\alpha$ and $\alpha'$ represent two thick lines in $\Res_\Delta(y)$ (because 
$\alpha\cap\pi$ is a thick line in $\alpha$, and $\alpha'\cap\pi'$ is a thick line in $\alpha'$), again a 
contradiction.

\emph{Suppose now that the line $x x'$ is contained in exactly two planes.} Then, by the 
structure of non-thick generalised pentagons, $x'$ is collinear to a line of $\pi$, and we see that 
$\Res_\Delta(x')$ contains two thick lines, again the same contradiction.

It is now straightforward to check that this implies that all points $p_x$ ($x\in P$), $p_K$ ($K\in\cL$) and 
$q_K$ ($K\in\cL$) are pairwise distinct, and that we have a geometry uniquely defined by the projective 
plane $\pi$ as above. Moreover, it defines a building in which each apartment contains both $\pi$ and 
$\pi'$ and is unambiguously determined by a triangle in $\pi$ (or, equivalently, in $\pi'$). Clearly, the 
geometry $\Delta(\pi)$ is a quotient of the building by a group of order~$2$.

The proof is complete.
\end{proof}

\begin{lem}\label{Case3} 
Suppose $\Delta$ satisfies \emph{(LL)} and does not contain any thick plane 
or any thick point, but there is a line with at least 
three points, or a line contained in at least three planes. 
Then either $\Delta$ is a building, or it is a quotient of a building by a cyclic group.
\end{lem} 

\begin{proofsketch} Similarly to \cref{Case1} and \cref{Case2}, we obtain the 
following general description of such a geometry in case it conforms to a building. 
Let $S_1,S_2,S_3$ be three mutually disjoint sets of 
size at least~$2$. Define the point set of $\Delta(S_1,S_2,S_3)$ as the union 
$(S_1\times S_2)\cup(S_2\times S_3)\cup(S_3\times S_1)$. The (potentially) thick lines are, with 
indices taken modulo $3$, the sets $(s_i)=\{(s_{i-1},s_i)\mid s_{i-1}\in S_{i-1}\}$, $s_i\in S_i$. The thin 
lines are of the form $\{(s_{i-1},s_i),(s_i,s_{i+1})\}$, $s_j\in S_j$, $j=i-1,i,i+1$, $i\in\{1,2,3\}$. The thin 
planes are $\{(s_1,s_2),(s_2,s_3),(s_3,s_1)\}$, for $s_i\in S_i$, $i=1,2,3$. Finally, the non-thick planes 
are $[s_i,s_{i+1}]=(s_i)\cup\{(s_i,s_{i+1})\}$, $s_i\in S_i$, $s_{i+1}\in S_{i+1}$, $i\in\{1,2,3\}$.

We now describe the quotients. Let $\rho_i$ be a fixed-point-free 
permutation of $S_i$, $i=1,2,3$, such that all cycles of $\rho_i$ are finite and have equal length, this 
length being independent of $i$. In the above description, we identify $(s_i,s_{i+1})$ with 
$(s_i^{\rho_i},s_{i+1}^{\rho_{i+1}})$. This produces a quotient which is still a geometry of type 
$\Hthree$ satisfying (Int), but not a building. We leave the cumbersome proofs to the reader.
\end{proofsketch}

Summarising, we obtain the following conclusion.

\begin{prop}\label{classification}
Let $\Delta$ be non-thick and suppose it satisfies \emph{(LL)}. Then either it is a weak building, or it is a quotient of a weak building.
\end{prop}

In view of the preceding discussion, we can now extend \cref{B'} to the non-thick case, 
thereby obtaining \cref{mainresultB}.

\textbf{Theorem \ref{mainresultB}.}
\emph{A geometry $\Delta$ of type $\Hthree$ satisfying} {(Int)} \emph{and} {(PP)} \emph{is a building.}

\begin{proof}
With \cref{B'}, it suffices to consider the non-thick case. In view of \cref{classification}, we need to prove 
that a proper quotient $\Delta'$ of a weak building $\Delta$ of type $\Hthree$ does not satisfy (PP). Suppose that 
$\Delta'$ is a proper quotient. In case $\Delta$ has a thick point or plane, we claim that $\Delta$ contains a proper quotient of an 
icosahedron. Indeed, consider first the case of a thick point $p$. Let $\rho$ be the polarity of $\Res_\Delta(p)$ needed to construct $\Delta'$ from $\Delta$ as in the proof of \cref{Case1}. We construct an ordinary pentagon in $\Res_\Delta(p)$ stable under $\rho$ as follows. Pick an arbitrary point $a$ of $\Res_\Delta(p)$ and an arbitrary line $L$ through $a$. Since $\rho$ is anisotropic,  $a^\rho$ is opposite $a$ and $L^\rho$ is opposite $L$. It follows that there is a unique pentagon through $\{a,L\}$ and $\{a^\rho,L^\rho\}$, and it is hence stabilised by $\rho$. Now the apartment of $\Delta$ defined by $p$ and this ordinary pentagon in $\Res_\Delta(p)$ is mapped onto itself by the quotient map producing $\Delta'$. Hence the claim is proved.  Similarly for the case of a thick plane.  But such a quotient does not satisfy (PP), since all points are mutually collinear and if each triangle were contained in a plane, then the residue at any point is clearly not going to be a (generalised, but thin) pentagon. Hence there is a triangle that is not contained in a plane, and two points of such triangle violate (PP).  If $\Delta$ does not contain any thick point or plane, then we are in the situation of \ref{Case3}. With the notation of the proof of the latter, we have, for 
arbitrary $s_1,s_1'\in S_1$, $s_2\in S_2$ and $s_3,s_3'\in S_3$, that
\[
(s_3',s_1)\perp(s_1,s_2)\perp(s_2,s_3)=(s_2^{\rho_2},s_3^{\rho_3})\perp(s_3^{\rho_3},s_1'),
\]
where $\perp$ denotes collinearity. Since both $(s_1,s_2)$ and $(s_2^{\rho_2},s_3^{\rho_3})$ are 
collinear to $(s_3^{\rho_3},s_1)$, but these three are not contained in a plane, (PP) would assert that 
$(s'_3,s_1)$ and $(s_3^{\rho_3},s_1')$ are always contained in a line, which is obviously not true.

The fact that buildings of type $\mathsf{H}_3$ satisfy (Int) and (PP) follows from the fact that in buildings two arbitrary flags are contained in an apartment. Thus, it suffices to check (LL), (O) and (PP) in a Coxeter complex of type $\Hthree$, where they obviously hold.    
\end{proof}

\textbf{Theorem \ref{mainresultA}.}
\emph{There exist both thick and non-thick geometries of type $\Hthree$ satisfying} (Int) \emph{that are not buildings.}

\begin{proof}
This follows directly from \cref{A'} and Classification \ref{classification}.
\end{proof}

\section{Remarks on type $\Hfour$}\label{sectionH4}
\begin{note}
Suppose that there exists a thick geometry $\Delta$ of type $\Hfour$ satisfying (Int) and the following analogue of (PP):

\begin{enumerate}
\item[] For any two points $p$ and $q$, if $p^\perp\cap q^\perp$ contains a line $L$ that does not lie in a 
$3$-dimensional projective subspace (i.e. a hyperline, or an element of type $4$) together with $p$ and 
$q$, then the set of points collinear to both $p$ and $q$ is contained in a plane.
\end{enumerate}

Then, according to (Res), $\Delta$ contains residues that are geometries of type $\Hthree$. Since the 
latter are subgeometries of $\Delta$, they satisfy (Int) and (PP). But thick geometries of type $\Hthree$ 
satisfying (Int) and (PP) do not exist, and hence thick geometries of type $\Hfour$ satisfying (Int) and 
the above analogue of (PP) do not exist.
\end{note}

\begin{note}
The quotient of the 600-cell by the automorphism group generated by the unique involution interchanging opposite vertices yields a thin geometry of type $\Hfour$ that is not a building. 
Although the above analogue of (PP) is satisfied, a further property is needed to single out the buildings of type $\Hfour$ from the general family of geometries of that type. 
It also remains open whether a thick geometry of type $\Hfour$ exists, with or without the extra property~(Int).
\end{note}

\section*{Acknowledgements}

The first author is grateful to the anonymous referee of \cite{Bus:26} for the idea for this project.
Furthermore, the authors want to thank Prof.\ Bernhard M\"uhlherr for interesting conversations and helpful comments.
\section*{Statement about the use of AI}

The authors used AI tools solely for the purpose of identifying typographical errors. 
No AI tools were used in the mathematical content, proofs, or arguments of this article.
\section*{Data availability statement}

The authors declare that there was no data used in this article, since it contains purely theoretical work.

\end{document}